\documentclass[hidelinks,english]{article}

\usepackage{./mymath}
\usepackage{./mysettings}

\usepackage{pgfplots}
\usetikzlibrary{math,arrows,intersections,decorations.pathreplacing}
\pgfplotsset{compat=1.18}
\providecommand{\plotdir}{plots}  
\usepackage{pgfplotstable}

\definecolor{okabeBlue}{HTML}{0072B2}
\definecolor{okabeVermillion}{HTML}{D55E00}
\definecolor{okabeGreen}{HTML}{009E73}
\definecolor{okabeOrange}{HTML}{E69F00}
\definecolor{okabeSkyBlue}{HTML}{56B4E9}

\newsavebox\paperplotbox
\newif\ifpaperplotmeasure
\newif\ifpaperplotexact 
\newif\ifpaperplotsecant 
\newcommand{\inputplot}[2][]{{%
    \pgfplotsset{plot opts/.style={#1}}%
    \paperplotexacttrue
    \global\paperplotsecantfalse
    \global\let\paperplotrequested\relax
    \paperplotmeasuretrue
    \sbox\paperplotbox{\input{\plotdir/#2}}%
    \ifx\paperplotrequested\relax
        \usebox\paperplotbox
    \else
        \pgfmathsetlengthmacro\paperplotaxiswidth{\paperplotrequested - \wd\paperplotbox + \paperplotmeasurewidth}%
        \paperplotmeasurefalse
        \ifpaperplotsecant
            \pgfmathsetlengthmacro\paperplotfirsttotal{\wd\paperplotbox}%
            \pgfmathsetlengthmacro\paperplotaxiswidth{0.8*\paperplotmeasurewidth}%
            \sbox\paperplotbox{\input{\plotdir/#2}}%
            \pgfmathsetmacro\paperplotslope{(\paperplotfirsttotal - \wd\paperplotbox)/(0.2*\paperplotmeasurewidth)}%
            \pgfmathsetlengthmacro\paperplotaxiswidth{\paperplotmeasurewidth + (\paperplotrequested - \paperplotfirsttotal)/\paperplotslope}%
        \fi
        \input{\plotdir/#2}%
    \fi
}}

\newcommand{\plotrowsep}{0.02\textwidth}
\newcommand{\inputplotrow}[3][]{{%
    \paperplotexacttrue
    \def\paperplotrown{0}%
    \foreach \paperplotname in {#3} {\pgfmathtruncatemacro\tmp{\paperplotrown+1}\global\let\paperplotrown\tmp}%
    \pgfmathsetlengthmacro\paperplotrowwidth{#2/\paperplotrown}%
    \pgfplotsset{plot opts/.style={width=\paperplotrowwidth, #1}}%
    \paperplotmeasuretrue
    \gdef\paperplotrowlabels{0pt}%
    \foreach \paperplotname in {#3} {%
        \sbox\paperplotbox{\input{\plotdir/\paperplotname}}%
        \pgfmathsetlengthmacro\tmp{\paperplotrowlabels + \wd\paperplotbox - \paperplotmeasurewidth}%
        \global\let\paperplotrowlabels\tmp
    }%
    \pgfmathsetlengthmacro\paperplotaxiswidth{(#2 - \paperplotrowlabels - (\paperplotrown-1)*\plotrowsep)/\paperplotrown}%
    \paperplotmeasurefalse
    \foreach \paperplotname [count=\i] in {#3} {\ifnum\i>1 \hfill\fi\input{\plotdir/\paperplotname}}%
}}

\def\paperplotautoheight{auto}
\pgfplotsset{
    plot opts/.style={},
    ratio/.initial=0.75,
    apply ratio/.belongs to family=/pgfplots,
    secant width/.code={\global\paperplotsecanttrue},
    apply ratio/.code={%
        \ifpaperplotexact\else
            \pgfmathsetlengthmacro\paperplotaxiswidth{\pgfkeysvalueof{/pgfplots/width} - 45pt}%
        \fi
        \ifpaperplotmeasure
            \pgfmathsetlengthmacro\paperplotrequestedtmp{\pgfkeysvalueof{/pgfplots/width}}%
            \global\let\paperplotrequested\paperplotrequestedtmp
            \pgfmathsetlengthmacro\paperplotmeasurewidthtmp{\paperplotrequested - 45pt}%
            \global\let\paperplotmeasurewidth\paperplotmeasurewidthtmp
            \let\paperplotaxisw\paperplotmeasurewidth
        \else
            \let\paperplotaxisw\paperplotaxiswidth
        \fi
        \pgfkeyslet{/pgfplots/width}\paperplotaxisw
        \pgfkeysgetvalue{/pgfplots/height}\paperplotheight
        \ifx\paperplotheight\paperplotautoheight
            \pgfmathsetlengthmacro\paperplotheight{\paperplotaxisw*\pgfkeysvalueof{/pgfplots/ratio}}%
            \pgfkeyslet{/pgfplots/height}\paperplotheight
        \fi
        \pgfkeysalso{/pgfplots/scale only axis=true}%
    },
}

\pgfplotsset{
    paper axis/.style={
        width=\linewidth, height=auto,
        grid=both,
        major grid style={line width=0.3pt, black!18},
        minor grid style={line width=0.2pt, black!8},
        axis line style={line width=0.5pt},
        tick style={line width=0.4pt, black},
        tick align=inside,
        label style={font=\small},
        tick label style={font=\footnotesize},
        ylabel near ticks, xlabel near ticks,
        every axis plot/.append style={line width=0.9pt},
        unbounded coords=jump,
        clip mode=individual, 
        legend cell align=left,
        /pgf/number format/1000 sep={},
        legend style={font=\scriptsize, draw=none, fill=white, inner sep=1pt},
        legend pos=north east,
    },
    paper linear/.style={paper axis, minor tick num=1, scaled ticks=false},
    main legend/.style={
        legend columns=-1,
        legend style={font=\footnotesize, draw=black, line width=0.4pt, inner xsep=3pt, inner ysep=2pt,
            nodes={inner ysep=2pt},
            /tikz/every even column/.append style={column sep=0.8em}},
    },
    top legend/.style={main legend, legend style={at={(0.5,1.03)}, anchor=south}},
    legend only/.style={
        paper axis, hide axis, scale only axis, width=1pt, height=1pt,
        xmin=0, xmax=1, ymin=0, ymax=1,
        main legend, legend style={at={(0.5,0.5)}, anchor=center},
    },
}

\pgfplotsset{
    fit color/.initial=black,
    series marks/.style={mark options={solid, fill=.!30!white}},
    series 1/.style={color=okabeBlue,       solid, mark=*,         mark size=1.5pt,  series marks, fit color=okabeBlue},
    series 2/.style={color=okabeVermillion, solid, mark=square*,   mark size=1.3pt,  series marks, fit color=okabeVermillion},
    series 3/.style={color=okabeGreen,      solid, mark=triangle*, mark size=2.3pt,  series marks, fit color=okabeGreen},
    series 4/.style={color=okabeOrange,     solid, mark=diamond*,  mark size=2.15pt, series marks, fit color=okabeOrange},
    series 5/.style={color=okabeSkyBlue,    solid, mark=pentagon*, mark size=1.7pt,  series marks, fit color=okabeSkyBlue},
    fit offset/.initial=0.3,
    fit line/.style={color=\pgfkeysvalueof{/pgfplots/fit color}, no marks, line width=0.6pt,
        dash pattern=on 3pt off 1.5pt, unbounded coords=discard, forget plot},
    /pgf/number format/slope/.style={fixed, fixed zerofill, precision=2},
    modred 1/.style={series 1},
    modred 2/.style={series 2},
    modred 3/.style={series 3},
    modred 4/.style={series 4},
    r 1/.style={series 1},
    r 2/.style={series 2},
    r 3/.style={series 3},
    r 4/.style={series 4},
    r 20/.style={series 5},
    normU/.style={series 1},
    normUbar/.style={series 2},
    normInv/.style={series 1},
    normInvExt/.style={series 2},
}
\tikzset{fit label/.style={anchor=west, font=\scriptsize, inner sep=2pt}}

\pgfplotsset{
    modred axis/.style={
        paper axis, xlabel={$n$},
        xmin=1, xmax=130, ymin=1e-6, ymax=1e5,
        ytick={1e-6,1e-4,1e-2,1e0,1e2,1e4},
        every axis plot/.append style={mark indices={1,2,3,4,5,8,13,20,32,50,80,128}},
    },
    stability axis/.style={paper linear, xlabel={$n$}, xtick=data},
    diverging axis/.style={paper axis, xlabel={$n$}, ytick={1,2,5,10}, log ticks with fixed point},
    diverging zoom axis/.style={paper axis, xlabel={$n$}, xmin=210, xmax=2210, xtick={250,500,1000,2000},
        log ticks with fixed point},
}

\newcommand{\paperplotbegin}[3]{%
    \pgfplotstableread{\plotdir/data/#3.dat}\plottable
    \IfFileExists{\plotdir/data/#3_fits.dat}{\pgfplotstableread{\plotdir/data/#3_fits.dat}\plotfits}{}%
    \begin{tikzpicture}%
    \begin{#1}[#2, plot opts, apply ratio]%
}

\NewDocumentCommand{\addseries}{m m o}{%
    \IfValueTF{#3}{%
        \addplot[#1] table[x index=0, y=#2] {\plottable};
        \addlegendentry{#3}%
    }{%
        \addplot[#1, forget plot] table[x index=0, y=#2] {\plottable};%
    }%
}

\NewDocumentCommand{\addfit}{O{\pgfkeysvalueof{/pgfplots/fit offset}} m m m}{%
    \begingroup\pgfplotsset{#2}\xdef\paperplotfitcolor{\pgfkeysvalueof{/pgfplots/fit color}}\endgroup
    \pgfplotstablegetelem{0}{#3}\of\plotfits\let\paperplotrate\pgfplotsretval
    \pgfplotstablegetelem{1}{#3}\of\plotfits\let\paperplotxend\pgfplotsretval
    \pgfplotstablegetelem{2}{#3}\of\plotfits\let\paperplotyend\pgfplotsretval
    \pgfkeys{/pgf/fpu=true, /pgf/fpu/output format=sci}%
    \pgfmathparse{\paperplotyend*#1}\let\paperplotyend\pgfmathresult
    \pgfkeys{/pgf/fpu=false}%
    \edef\paperplotfit{%
        \noexpand\addplot[#2, fit line] table[x index=0, y expr=\noexpand\thisrow{fit#3}*#1] {\noexpand\plottable};
        \noexpand\node[fit label, text=\paperplotfitcolor] at ({rel axis cs:1,0} |- {axis cs:\paperplotxend,\paperplotyend})
            {$#4^{\noexpand\pgfmathprintnumber[slope]{\paperplotrate}}$};}%
    \paperplotfit
}

\newcommand{\solutionrenderer}{paraview}
\pgfplotsset{
    solution axis/.style={
        paper axis, grid=major, secant width,
        xmin=0, xmax=1, ymin=0, ymax=1, zmin=-1, zmax=1,
        xtick={0,0.5,1}, ytick={0,0.5,1}, ztick={-1,0,1},
        xlabel={$t$}, ylabel={$x$}, zlabel={$u(t,x)$}, ylabel style={rotate=-90},
    },
}

\newcommand{\papersurface}[1]{%
    \input{\plotdir/solution_#1_\solutionrenderer_points.tex}%
    \begin{tikzpicture}%
    \begin{axis}[solution axis, plot opts, apply ratio]%
        \edef\paperplotsurface{\noexpand\addplot3 graphics[points={\hybridpoints}]
            {\plotdir/solution_#1_\solutionrenderer.png};}%
        \paperplotsurface
    \end{axis}%
    \end{tikzpicture}%
}

\title{A unified framework for the analysis, numerical approximation and model reduction of linear operator equations,\\ Part II: Numerical approximation and applications}

\author{Moritz Feuerle\thanks{Institute for Numerical Mathematics, Ulm University, Germany (\texttt{moritz.feuerle@uni-ulm.de}, \texttt{karsten.urban@uni-ulm.de}).}
    \and Richard Löscher\thanks{Institute of Applied Mathematics, TU Graz, Austria (\texttt{loescher@math.tugraz.at}, \texttt{o.steinbach@tugraz.at}).}
    \and Olaf Steinbach\footnotemark[2]
    \and Karsten Urban\footnotemark[1]
}

\usepackage[most]{tcolorbox}
\makeatletter
\let\vrb@comment    \comment
\let\comment        \@undefined
\let\vrb@endcomment \endcomment
\def\tcb@@end@v@@d{%
  \vrb@endcomment%
  \tcb@layer@dec%
}
\def\tcb@@capture@v@@d{%
  \let\endtcolorbox\tcb@@end@v@@d%
  \vrb@comment%
}
\makeatother

\newtcolorbox{blackbox}{boxrule=.5pt, sharp corners, colback=white, colframe=black, notitle, breakable, enhanced}

\definecolor{colorOS}{rgb}{1,0.4,0}
\definecolor{colorRL}{rgb}{0,0.4,0}
\definecolor{colorMF}{rgb}{0,0.4,1}
\definecolor{colorKU}{rgb}{0.4,0,0.4}

\usepackage[todonotes={textsize=scriptsize}, defaultcolor=red]{changes}

\definechangesauthor[name={Moritz Feuerle},color=colorMF]{MF}
\definechangesauthor[name={Richard Loescher},color=colorRL]{RL}
\definechangesauthor[name={Olaf Steinbach},color=colorOS]{OS}
\definechangesauthor[name={Karsten Urban},color=colorKU]{KU}

\let\todoold\todo
\renewcommand{\todo}[1]{{\color{red} TODO: #1}}
\let\todonew\todo

\makeatletter
\let\Changes@outputold\Changes@output
\renewcommand{\Changes@output}[7]{\let\todo\todoold\Changes@outputold{#1}{#2}{#3}{#4}{#5}{#6}{#7}\let\todo\todonew}
\makeatother

\usepackage[final]{ifdraft}
\ifoptionfinal{ \newcommand{\mycheck}[1]{#1} }{ \newcommand{\mycheck}[1]{{\begingroup\color{green!70!black}#1\endgroup}} }

\newcommand{\Asb}{{\mycheck{U}}} 
\newcommand{\As}{{\mycheck{\overbar{U}}}} 
\newcommand{\Ase}{{\mycheck{X}}} 

\newcommand{\Ts}{{\mycheck{V}}} 
\newcommand{\Tsp}{{\mycheck{H}}} 
\newcommand{\Tse}{{\mycheck{Y}}} 

\newcommand{\Bb}{{\mycheck{B}}} 
\newcommand{\B}{{\mycheck{\overbar{B}}}} 

\newcommand{\cL}{\mycheck{\mathcal{L}}} 
\newcommand{\cP}{\mycheck{\mathcal{P}}} 
\newcommand{\Lis}{\mycheck{\cL_{\mathrm{is}}}} 
\newcommand{\cT}{\mycheck{\mathcal{T}}} 
\newcommand{\cE}{\mycheck{\mathcal{E}}} 
\newcommand{\cR}{\mycheck{\mathcal{R}}} 
\newcommand{\cN}{\mycheck{\mathcal{N}}} 
\newcommand{\cH}{\mycheck{\mathcal{H}}} 
\newcommand{\PolP}{\mycheck{\mathbb{P}}} 
\newcommand{\PolQ}{\mycheck{\mathbb{Q}}} 

\let\vecarrow\vec
\renewcommand{\vec}[1]{\bm{\uline{#1}}} 
\newcommand{\mattmp}[1]{\bm{\uline{#1}}}
\newcommand{\mat}[1]{\expandafter\mattmp#1} 

\crefalias{setting}{enumi}
\Crefname{setting}{Setting}{Settings}

\newcommand\blfootnote[1]{%
  \begingroup
\renewcommand\thefootnote{}\footnote{#1}%
  \addtocounter{footnote}{-1}%
  \endgroup
}
\newcommand{\keywords}[1]{
\blfootnote{\textbf{Keywords} #1}}
\newcommand{\subjclass}[1]{
\blfootnote{\textbf{MSC} #1}}
  
\begin{document}

\maketitle
\begin{abstract}
  This paper complements the unified \emph{completion-and-extension} framework to construct well-posed formulations for large classes of linear operator equations introduced in \cite{FeuerLSU2026} by the construction, numerical analysis and realization of optimally stable discretizations.

  Starting from a possibly unstable standard discretization, e.g., using finite elements of polynomial degree fitting to the order of the PDE, we apply the completion-and-extension concept to derive an optimally stable discretization. It turns out that we can reuse standard trial and test spaces as sets, but just need to modify the topology of the trial space by an operator-dependent norm. As a consequence, the arising linear systems remain the same, and existing fast solvers can be reused. We show applications and numerical experiments for the wave equation and the Stokes problem.

  Finally, we apply the framework to model order reduction of parameterized PDEs. We show the effect of the discrete completion-and-extension concept: (i) we derive an error-residual \emph{identity}, (ii) we show that the residual can be evaluated online-efficient, (iii) the Kolmogorov $n$-width is no longer an appropriate upper bound since we get parameter-dependent trial spaces. Corresponding numerical results are shown.
\end{abstract}



\section{Introduction}\label{ch: introduction}
In the first part of this work in \cite{FeuerLSU2026}, we have introduced a unified framework to construct well-posed formulations for large classes of linear operator equations including elliptic, parabolic, and hyperbolic partial differential equations (PDEs). This general approach incorporates known weak variational formulations as well as novel space-time variational forms of the hyperbolic wave equation. The main concept is \emph{completion-and-extension} of operators starting from the strong form of the problem. Whereas the theoretical foundation for a unified approach was laid in \cite{FeuerLSU2026}, this paper is concerned with the construction, numerical analysis and realization of numerical approximation methods and also model reduction of parameterized linear operator equations.

We start by a \emph{standard} discretization, e.g., using finite elements of polynomial degree fitting to the order of the PDE. In cases where this approach does not yield a uniformly stable discretization, we apply the completion-and-extension concept from \cite{FeuerLSU2026}. It turns out that we can reuse standard trial and test spaces as sets, but just need to modify the topology of the trial space by an operator-dependent norm. Appropriately discretizing the arising (infinite-dimensional) operator-dependent inner product yields an optimally stable discretization. As we can reuse trial and test functions, the arising linear systems remain the same -- the error is just measured in a different norm. This means that existing fast solvers can also be reused.

This discrete completion-and-extension concept is applied to the wave equation, where a straightforward approach towards constructing a variational formulation by integration by parts yields an ill-posed problem. We show also by numerical experiments that only the extended method converges. As a second example we consider an unstable discretization of the Stokes problem, where again the discrete completion-and-extension concept yields uniform stability.

Finally, we apply the framework to model order reduction of parameterized PDEs. We show the effect of the discrete completion-and-extension concept: (i) we derive an error-residual \emph{identity}, (ii) we show that the residual can be evaluated online-efficient, (iii) the Kolmogorov $n$-width is no longer an appropriate upper bound since we get parameter-dependent trial spaces. Our numerical results indicate, however, that the discrete completion-and-extension concept yields reduction rates which are optimal as compared to the regularity of the solution.

\subsection{Related work}\label{sec: related work}
This discrete approach is closely related to residual minimization and the discontinuous Petrov--Galerkin (DPG) method \cite{DemkowiczGopalakrishnan2010,DemkowiczGopalakrishnan2011,DemkowiczGopalakrishnan2025}. In fact, the operator-induced norm in \eqref{eq: norm X = Bu} is the DPG energy norm, realized by a discrete inverse Riesz operator. Related variationally stabilized Petrov--Galerkin methods based upon (approximately) optimal test spaces were developed in \cite{CohenDahmenWelper2012,DahmenHuangSchwabWelper2012,BroersenDahmenStevenson2018}, and residual minimization in discrete dual norms is analyzed in \cite{MugaZee2020,MonsuurStevensonStorn2024}. Methods with optimal continuity and inf-sup constants have also been constructed in \cite{BuiThanhDemkowiczGhattas2013,BuiThanhDemkowiczGhattasFriedrichs2013} and by ultraweak formulations, e.g., \cite{BrunkenSmetanaUrban2019,BFRU22,HenningPalittaSimonciniUrban2022}. In contrast, we keep standard trial and test spaces and thus the linear system, change only the topology of the trial space, and interpret it as a discretization of the completion from \cite{FeuerLSU2026}, which also covers problems whose original formulation is \emph{not} well-posed (cf.\ \Cref{rm: dpg}).

For parabolic problems, a suitable space-time variational formulation is known to be well-posed \cite{DautrayLions,SchwabStevenson2009}, and uniformly stable discretizations are obtained by suitable pairs of trial and test spaces or by minimal residual and least-squares methods \cite{Andreev2013,Steinbach2015,StevensonWesterdiep2021,FuehrerKarkulik2021,GantnerStevenson2021}. For the wave equation, the standard space-time variational formulation is not inf-sup stable \cite{SteinbachZank22}. Remedies include generalized inf-sup stable formulations \cite{SteinbachZank2020,SteinbachZank22}, a modified Hilbert transformation \cite{LoescSZ2022,LoescSZ2024}, ultraweak \cite{HenningPalittaSimonciniUrban2022}, space-time DPG \cite{GopalakrishnanSepulveda2019,ErnestiWieners2019}, least-squares \cite{FuehrerGonzalezKarkulik2025,KoetheLoescherSteinbach2026}, and coercive formulations \cite{BignardiMoiola2025}, as well as unconditionally stable isogeometric discretizations \cite{FerrariFraschiniLoliPerugia2024,FerrariPerugiaZampa2026}. Instead, we use standard piecewise linear finite elements and only change the trial topology.

Within the reduced basis method for model order reduction, stability for non-coercive problems requires using supremizers or residual-minimizing Petrov--Galerkin projections \cite{MadayPateraRovas2002,RozzaVeroy2007,GernerVeroy2012,CarlbergBaroneAntil2017} and (bounds for) inf-sup constants \cite{SCM}. Space-time reduced basis methods based upon Petrov--Galerkin formulations were developed in \cite{Yano2014,YanoPateraUrban2014,GlasMayerhoferUrban2017}; for parabolic problems, an optimally stable space-time formulation was shown to yield sharp residual-based error bounds in \cite{UrbanPatera2014}. Optimally stable formulations have further been combined with model reduction in \cite{DahmenPleskenWelper2014,BrunkenSmetanaUrban2019,EngwerOhlbergerRenelt2024,HinzeKahleStahl2026,KeithOhlberger2026}, and DPG-based residual losses with parameter-dependent trial spaces were used to learn parameter-to-solution maps in \cite{BachmayrDahmenOster2025}. The slow decay of the Kolmogorov $n$-width for transport and wave problems \cite{OR16,GU19,AGU25} remains a fundamental limitation of linear methods and has motivated nonlinear model reduction \cite{Peherstorfer2022,HesthavenPeherstorferUnger2026}. Our framework yields an online-efficient error-residual \emph{identity} without computing inf-sup constants.

\subsection{Organization of the material}
After collecting some notation and basic facts, we review the required abstract framework from \cite{FeuerLSU2026} in \Cref{sec: part I}. \Cref{sec: discretization} is devoted to the introduction of the discrete completion-and-extension concept including the construction of appropriate trial and test spaces, the discretization of the operator-induced inner product, the analysis of the stability and the numerical realization. The examples of the wave equation and the Stokes problem are presented in \Cref{ch: applications} and the use of the discrete completion-and-extension concept for model order reduction is presented in \Cref{ch: mor}.

\subsection{Notation and basic facts}\label{sec: notation}
All spaces are assumed to be vector spaces over a common field $\F\in\set{\R,\C}$. For a normed vector space $\Ase$, we denote by $\norm{\cdot}_\Ase$ its norm and by $\Ase'$ its dual  ($\F=\R$) resp.\ anti-dual space ($\F=\C$). If $\Ase$ is an inner product space, we denote its inner product by $\inner{\cdot,\cdot}_\Ase$. Hence, the inner product is a bilinear ($\F=\R$) resp.\  sesquilinear\footnote{Sesquilinear means linear in the first and anti-linear in the second argument.} form ($\F=\C$). Further, we denote by $\pairing{\cdot,\cdot}{\Ase}:\Ase'\times \Ase\ra\F$ the \emph{duality pairing} (or \emph{evaluation map}), given by $\pairing{f,x}{\Ase} \deq f(x)$ for $f\in \Ase'$ and $x\in \Ase$, which is also  a bilinear or sesquilinear form, respectively. For two Banach spaces $\Ase,\Tse$, we denote the space of all \emph{linear and bounded operators} by
$\cL(\Ase,\Tse') \deq \set{B:\Ase\ra \Tse'\,:\, B \text{ is linear and } \norm{B}_{\cL(\Ase,\Tse')} < \infty}$,
with $\norm{B}_{\cL(\Ase,\Tse')} \deq \sup\limits_{x\in \Ase\setminus\set{0}} \frac{\norm{Bx}_{\Tse'}}{\norm{x}_\Ase},$
and the space of all \emph{linear isomorphisms} by\footnote{By the open mapping theorem, bijectivity already implies $B^{-1}\in\mathcal{L}(Y',X)$, e.g., \cite[Cor. 2.7]{Brezi2011}. We still include it in the definition to stress this property.}
\begin{equation*}
    \Lis(\Ase,\Tse') \deq \set{B \in \cL(\Ase,\Tse')\,:\, B \text{ bijective and } B^{-1} \in \cL(\Tse',\Ase)}.\label{eq: Lis}
\end{equation*}
As usual, we call $B \in \cL(\Ase,\Tse')$ \emph{isometric}, if $\norm{B}_{\cL(\Ase,\Tse')} = \norm{B^{-1}}_{\cL(\Tse',\Ase)} = 1$. Given $B\in \cL(\Ase,\Tse')$ and $f\in \Tse'$, seeking for an unknown $x\in\Ase$, we call $Bx=f$ in $\Tse'$ interpreted as $\pairing{Bx,y}{\Tse} = \pairing{f,y}{\Tse}$ for all $ y\in\Tse$, a \emph{linear operator equation}. We call it \emph{well-posed} (in the sense of Hadamard, \cite{Hadam1902}) if $B\in\Lis(\Ase,\Tse')$ and \emph{optimally stable} if $B$ is isometric. Further, for a Hilbert space $\Tsp$, we denote by $R_{\Tsp} \in \Lis(\Tsp,\Tsp')$ the isometric \emph{Riesz operator} given by
\begin{equation}\label{eq: riesz operator}
    \pairing{R_{\Tsp}x,y}{\Tsp} \deq \inner{x,y}_\Tsp\quad\forall x,y\in\Tsp.
\end{equation}
In addition, it holds $\inner{\cdot,\cdot}_{\Tsp'} = \pairing{\cdot,R_{\Tsp}^{-1}\cdot}{\Tsp}$, $\norm{\cdot}_{\Tsp} = \norm{R_{\Tsp}\cdot}_{\Tsp'}$ and $\norm{\cdot}_{\Tsp'} = \norm{R_{\Tsp}^{-1}\cdot}_{\Tsp}$.
Further, for $B \in \cL(\Ase,\Tse')$, $B^* \in \cL(\Tse,\Ase')$ denotes the \emph{adjoint operator} given by $\pairing{B^*y,x}{\Ase} \deq \pairing{B x,y}{\Tse}$ for all $x\in \Ase$ and all $y \in\Tse$.
For two normed vector spaces $\Ase,\Tse$ with $\Ase\subseteq \Tse$, we call $\Ase$ \emph{continuously embedded} in $\Tse$ (abbreviated \enquote{$\Ase\hookrightarrow \Tse$}) if there exists an \emph{embedding constant} $C<\infty$ such that $\norm{x}_\Tse \leq C\norm{x}_\Ase$ for all $x\in \Ase$.
Further, we denote by $\Ase\subseteq_d \Tse$, that $\Ase$ is dense in $\Tse$, and by $\Ase \hookrightarrow_d \Tse$, that $\Ase \subseteq_d \Tse$ and $\Ase \hookrightarrow \Tse$.
\begin{remark}[{{\cite[\S 5 Remark 3]{Brezi2011}}}]\label{rm: gelfand}
    Let $\Ase \hookrightarrow_d \Tsp$ be Banach spaces with embedding constant $C$.
    \begin{compactenum}[(i)]
        \item It holds $\Tsp' \hookrightarrow \Ase'$ with embedding constant $C$.
        \item If $\Ase$ is reflexive, it holds $\Tsp' \hookrightarrow_d \Ase'$.
        \item Let $\Tsp$ be a Hilbert space. Identifying $\Tsp \cong \Tsp'$ using the Riesz operator, we get
        \begin{equation}\label{eq: gelfand}
            \Ase \hookrightarrow_d \Tsp \cong \Tsp' \hookrightarrow \Ase',
        \end{equation}
        as well as $\norm{x}_\Tsp \leq C\norm{x}_\Ase$, $x\in \Ase$, $\norm{x}_{\Ase'} \leq C\norm{x}_\Tsp$, $x\in \Tsp$
        and for the duality paring holds
        \begin{align}
            \pairing{f,x}{\Ase} = \inner{f,x}_\Tsp \qquad\forall f\in \Tsp,\ \forall x\in \Ase.\label{eq: gelfand pairing = product}
        \end{align}
        Eq.\ \eqref{eq: gelfand} is usually called a \emph{Gelfand triple} denoted by $(\Ase,\Tsp,\Ase')$.\\
        Note: If $\Ase$ is a Hilbert space itself, there exists the natural Riesz isomorphism between $\Ase$ and $\Ase'$, but it is not viewed as the identity map, i.e., $\Ase\not\cong \Ase'$. Instead, we use the Riesz isomorphism between $\Tsp$ and $\Tsp'$ as the identity map to identify $\Tsp \cong \Tsp'$. To be more specific, for $x\in \Ase$, the dual norm is to be understood as $\norm{x}_{\Ase'} = \norm{R_\Tsp x}_{\Ase'} = \sup\limits_{0\ne y\in X}\frac{\inner{x,y}_\Tsp}{\norm{y}_\Ase}$ and \emph{not} as $\norm{R_\Ase x}_{\Ase'}= \sup\limits_{0\ne y\in X}\frac{\inner{x,y}_\Ase}{\norm{y}_\Ase}$, i.e., we use $\inner{\cdot,\cdot}_\Tsp$ instead of $\inner{\cdot,\cdot}_\Ase$.
    \end{compactenum}
\end{remark}

\section{Well-posed variational formulation by completion and extension}\label{sec: part I}
We recall (in simplified form) those results from \cite{FeuerLSU2026} (part I of this paper) needed here.
Let $\Asb$ and $\Ts$ be two Hilbert spaces\footnote{To keep the notation clear, we use the letters $\Ase,\Tse$ to denote general (abstract) spaces and reserve the letters $\Asb,\Ts$ to denote the trial and test space used for the operator equation \crefl{eq:operator-equation}.}, each forming a Gelfand triple with the common pivot Hilbert space $\Tsp$\footnote{We assume here for simplicity the same Hilbert space $H$ for $U$ and for $V$, even though everything what is said can be extended to different Hilbert spaces $H_U$ and $H_V$ as well.
}, i.e.
\begin{equation}\label{eq:As Ts gelfand}
    \Asb \hookrightarrow_d \Tsp\cong \Tsp' \hookrightarrow_d \Asb',\qquad
    \Ts\hookrightarrow_d \Tsp\cong \Tsp'\hookrightarrow_d \Ts'.
\end{equation}
Furthermore, let $\Bb \in \cL(\Asb,\Ts')$ be a linear and bounded operator, but $\Bb \not\in \Lis(\Asb,\Ts')$. Then, for given $f\in \Ts'$, we consider the problem
\begin{equation}\label{eq:operator-equation}
    \text{seek } u_* \in \Asb\quad:\quad \Bb u_* = f\text{ in }\Ts'.
\end{equation}
As we did not assume $\Bb \in \Lis(\Asb,\Ts')$,  \crefl{eq:operator-equation} might be \emph{not} well-posed (there does not need to exist a unique solution for \emph{all} $f\in \Ts'$), but instead we assume that \crefl{eq:operator-equation} as well as the adjoint problem are well-posed only on some dense subspaces (think, e.g., of smooth data). This is formalized as follows.

\begin{assumption}\label{as: well-posedness assumption}
    Let $\Asb,\Ts,\Tsp$ be  Hilbert spaces such that \crefl{eq:As Ts gelfand} holds, $\Bb \in \cL(\Asb,\Ts')$, and let $\Ase,\Tse \subseteq_d \Tsp$ be two dense subspaces. Assume, that:
    \begin{enumerate}[i),nosep]
        \item  \crefl{eq:operator-equation} admits a solution $u_* \in \Asb$ for each $f \in \Tse$ such that $\norm{u_*}_{\Asb} \leq C \norm{f}_{\Tsp}$
              for some $C<\infty$;
        \item the adjoint problem of \crefl{eq:operator-equation}, namely to find $v_* \in \Ts$ such that $\Bb^* v_* = g$ in $\Asb'$, admits a solution for each $g\in \Ase$ with  $\norm{v_*}_{\Ts} \leq C^* \norm{g}_{\Tsp}$ for some $C^*<\infty$.
    \end{enumerate}
\end{assumption}

If \Cref{as: well-posedness assumption} holds, $\norm{\Bb\cdot}_{\Ts'}: \Asb\ra \R$ defines a norm on $\Asb$ and we denote by $\As$ the uniquely defined completion of $\Asb$ w.r.t.\    $\norm{\Bb\cdot}_{\Ts'}$. We denote by $\B \in\cL(\As,\Ts')$ the uniquely defined continuous extension (by density of $\Asb$ in $\As$) of $\Bb$ from $\Asb$ to $\As$ and we equip $\As$ with the inner product
\begin{equation}\label{eq: norm X = Bu}
    \inner{\cdot,\cdot}_{\As} \deq \inner{\B\cdot,\B\cdot}_{V'}.
\end{equation}
Then, we consider the \enquote{extended problem} (arising by extension) of \crefl{eq:operator-equation}, which reads:
\begin{equation}\label{eq:well-posed operator-equation}
    \text{seek } \bar{u}_* \in \As\quad:\quad \B \bar{u}_* = f\text{ in }\Ts'.
\end{equation}
By definition, it is obvious, that every solution $u_*$ of \eqref{eq:operator-equation} also solves \eqref{eq:well-posed operator-equation}, but not the other way around. The main results of \cite{FeuerLSU2026} then read.

\begin{theorem}\label{thm: part I}
    Let \Cref{as: well-posedness assumption} hold. Then, the space $\As$ is a Hilbert space, and
    \begin{equation}\label{eq: part I: gelfand}
        \Asb \hookrightarrow_d \As \hookrightarrow_d \Tsp\cong \Tsp' \hookrightarrow_d \As' \hookrightarrow_d \Asb',
    \end{equation}
    (i.e. $(\As,\Tsp,\As')$ forms again a Gelfand triple) with the embeddings given by
    \begin{equation}\label{eq: part I: embedding}
        \norm{u}_{\As} \leq \norm{\Bb}_{\cL(\Asb,\Ts')} \norm{u}_{\Asb}\quad\forall u\in \Asb,\qquad
        \norm{\bar{u}}_{\Tsp} \leq C^* \norm{\bar{u}}_{\As}\quad \forall \bar{u} \in\As.
    \end{equation}
    Moreover, \crefl{eq:well-posed operator-equation} is
    \emph{well-posed} and
    \emph{optimally stable}, i.e., 
    $\norm{\B}_{\cL(\As,\Ts')} = \norm{\B^{-1}}_{\cL(\Ts',\As)} = 1$.\hfill$\square$
\end{theorem}

\section{Discretization}\label{sec: discretization}

In this paper, we aim to discretize the abstract  operator equation \crefl{eq:well-posed operator-equation}. This amounts to construct
\begin{compactenum}
    \item a finite-dimensional subset $\As^\delta$ of $\As$,
    \item a finite-dimensional test space $\Ts^\delta\subset \Ts$ ensuring uniform (possibly optimal) stability,
    \item a discretization of the inner product \eqref{eq: norm X = Bu} on the completion $\As$ of $\Asb$, 
\end{compactenum}
in such a way that the resulting problem 
\begin{equation}\label{eq: abstract discrete problem}
    \text{seek }\bar{u}^\delta_* \in \As^\delta\quad:\quad \B \bar{u}^\delta_* = f\text{ in } [\Ts^\delta]'
\end{equation}
is well-posed and can efficiently be solved for given $f \in \Ts'$.

\subsection{Preparation and notation}

We start by collecting some notation concerning operators on finite-dimensional spaces.

\begin{notation}\label{notation: extension/restriction}
    Let $\Ase$ be a Hilbert space and $\Ase^\delta\subset\Ase$ a finite-dimensional subspace.
    \begin{itemize}[nosep]
        \item Denote by $\cE_{\Ase^\delta}:\Ase^\delta \to \Ase$ the injective \emph{extension} induced by the identity operator $\Id$ and by $\cR_{\Ase^\delta}:\Ase \to \Ase^\delta$ the surjective \emph{restriction} given by the orthogonal projection onto $\Ase^\delta$.
        \item Then, the injective extension $\cE_{[\Ase^\delta]'}:[\Ase^\delta]' \to \Ase'$ and surjective restriction $\cR_{[\Ase^\delta]'}:\Ase' \to [\Ase^\delta]'$ of the dual space $[\Ase^\delta]'$ read $\parens{\cE_{[\Ase^\delta]'} g^\delta}(x) = g^\delta \parens{\cR_{\Ase^\delta} x}$ and $\parens{\cR_{[\Ase^\delta]'}g}(x^\delta) = g \parens{\cE_{\Ase^\delta} x^\delta}$, respectively, for $x \in\Ase$, $g\in \Ase'$, $x^\delta \in \Ase^\delta$ and $g^\delta \in [\Ase^\delta]'$.
        \item We often omit the extension and restriction, e.g., for $\Bb:\Ase \to \Tse'$, we briefly write $\Bb:\Ase^\delta \to [\Tse^\delta]'$ to denote $\cR_{[\Tse^\delta]'} \Bb \cE_{\Ase^\delta}:\Ase^\delta \to [\Tse^\delta]'$ while for the application of the discrete inverse Riesz operator $R_{\Tse^\delta}^{-1}: [\Tse^\delta]' \to \Tse^\delta$ given in \crefl{eq: riesz operator} or the discrete dual norm $\norm{\cdot}_{[\Tse^\delta]'}: [\Tse^\delta]' \to \R$ to some $f\in \Tse'$, we briefly write $R_{\Tse^\delta}^{-1} f$ and $\norm{f}_{[\Tse^\delta]'}$ to denote $R_{\Tse^\delta}^{-1}\cR_{[\Tse^\delta]'} f$ and $\norm{\cR_{[\Tse^\delta]'}f}_{[\Tse^\delta]'}$, respectively.
    \end{itemize}
\end{notation}

Next, we introduce a  notion of a \enquote{suitable}  discretization. At a first glance, this might seem to be an \enquote{overkill}, but we will consider discretizations in time with some time step $\Delta t$ (which might also be adaptive), in space with some mesh size $h$ (which might also be adaptive) as well as tensor-product space-time discretizations $(\Delta t, h)$ or general non-tensor-product meshes in space and time. We aim at having a \emph{common} notation $\delta$ for all these cases. Moreover, the notation \enquote{$\delta_n$} also allows an arbitrary relation of $\Delta t_n$ and $h_n$ (with any CFL ratio).

\begin{definition}\label{def: discretization}
    Let $\Ase$ be a Hilbert space. We call 
    \begin{enumerate}[i),nosep]
        \item a finite-dimensional subspace $\Ase^\delta \subset \Ase$ a \emph{discretization} of $\Ase$;
        \item a sequence of discretizations $(\Ase^{\delta_n})_{n\in\N}$ of $\Ase$ a \emph{discretization strategy} of $\Ase$;
        \item a discretization strategy $(\Ase^{\delta_n})_{n\in\N}$ of $\Ase$ \emph{nested} if $\Ase^{\delta_n} \subset \Ase^{\delta_{n+1}}$ for all $n\in\N$;
        \item a discretization strategy $(\Ase^{\delta_n})_{n\in\N}$ of $\Ase$ \emph{suitable}, if  $\lim\limits_{n\to\infty}\inf\limits_{x^{\delta_n}\in\Ase^{\delta_n}} \norm{x-x^{\delta_n}}_\Ase = 0$ for all $x\in\Ase$.
    \end{enumerate}
    \smallskip
    Let $\Tse$ be a Hilbert space and $\Bb \in \cL(\Ase,\Tse')$. We call a sequence $(\Ase^{\delta_n}, \Tse^{\delta_n})_{n\in\N}$
    \begin{enumerate}[i),nosep,resume]
        \item\label{it: def: discretization: well-posed} a \emph{(nested/suitable) discretization strategy} for the operator $\Bb$, if $(\Ase^{\delta_n})_{n\in\N}$ and $(\Tse^{\delta_n})_{n\in\N}$ are (nested/suitable) discretization strategies of $\Ase$ and $\Tse$, respectively, and $\Bb: \Ase^{\delta_n} \to [\Tse^{\delta_n}]'$ is bijective (i.e. $\Bb \in \Lis(\Ase^{\delta_n}, [\Tse^{\delta_n}]')$) for all $n\in \N$.
    \end{enumerate}
    \smallskip
    We call a sequence $(\Bb: \Ase^{\delta_n} \to [\Tse^{\delta_n}]')_{n\in\N}$ of discrete operators
    \begin{enumerate}[i),nosep,resume]
        \item\label{it: def: discretization: bounded} \emph{uniformly bounded}, if $(\Ase^{\delta_n}, \Tse^{\delta_n})_{n\in\N}$ is a discretization strategy for $\Bb$ and $\norm{\Bb}_{L(\Ase^{\delta_n}, [\Tse^{\delta_n}]')} \leq C$ for all $n\in\N$ and some constant $C<\infty$ independent of $n$;
        \item\label{it: def: discretization: stable} \emph{uniformly (optimally) stable}, if $(\Bb: \Ase^{\delta_n} \to [\Tse^{\delta_n}]')_{n\in\N}$ and $(\Bb^{-1}: [\Tse^{\delta_n}]' \to \Ase^{\delta_n})_{n\in\N}$ are uniformly bounded (with $C=1$).
    \end{enumerate}
\end{definition}
\begin{remark}
    In the above definition, \crefl{it: def: discretization: well-posed} ensures that $\norm{\Bb}_{L(\Ase^{\delta_n}, [\Tse^{\delta_n}]')}, \norm{\Bb^{-1}}_{L([\Tse^{\delta_n}]', \Ase^{\delta_n})} < \infty$, while \crefl{it: def: discretization: bounded,it: def: discretization: stable} ensure, that these constants do not deteriorate for $n\to \infty$. Thereby, \crefl{it: def: discretization: stable} is also known as the \emph{discrete inf-sup} or \emph{LBB condition}, see e.g.\ \cite{AU2023} and references therein.
\end{remark}

\subsection{Suitable trial spaces}\label{sec:discrete-trial-space}
With these preparations at hand, we are going to show that any suitable discretization strategy for $\Asb$ also provides a suitable discretization strategy for the completion $\As$, just by replacing the norm of the discrete spaces $\norm{\cdot}_{\Asb}$ by $\norm{\cdot}_{\As}$, i.e. $$\As^\delta_{\!*} \deq (\Asb^\delta,\inner{\cdot,\cdot}_{\As}).$$
As $\As^{\delta}_{\!*}$ involves the inner product \eqref{eq: norm X = Bu}, which is not computable, we use the notation $\As^{\delta}_{\!*}$ to indicate this \enquote{intermediate} space and reserve $\As^{\delta}$ for the discrete space used for the discrete problem \crefl{eq: abstract discrete problem}.

\begin{lemma}\label{lm: suitable discretisation for As}
    Let $\sequence{\Asb^{\delta_n}}_{n\in\N}$ be a suitable discretization strategy for $\Asb$, then $\sequence{\As^{\delta_n}_{\!*}}_{n\in\N}$ is a suitable discretization strategy for $\As$.
\end{lemma}
\begin{proof}
    Clearly, $\sequence{\As^{\delta_n}_{\!*}}_{n\in\N}$ is a discretization strategy for $\As$ by $\Asb^{\delta_n} \subset\Asb\subseteq\As$. It remains to show that it is also suitable. To this end, let $\bar{u}\in\As$ and $\varepsilon>0$ be arbitrary. By $\Asb\subseteq_d \As$, there exists a $u\in\Asb$ such that $\norm{\bar{u}- u}_{\As} \leq \varepsilon/2$. By suitability, for sufficiently large $n\in\N$, choose $u_n\in\Asb^{\delta_n}$ such that $\norm{u-u_n}_{\Asb}< \varepsilon/(2\max\{ 1, \norm{\Bb}_{\cL(\Asb,\Ts')}\})$. 
    The continuous embedding \eqref{eq: part I: embedding} then yields
    \begin{align*}
        \norm{\bar{u} - u_n}_{\As}
        \le \norm{\bar{u} - u}_{\As}
        + \norm{\Bb}_{\cL(\Asb,\Ts')}\, \norm{u - u_n}_{\Asb}
        < \varepsilon,
    \end{align*}
    which concludes the proof.
\end{proof}

As seen in the above, we stress the fact that the convergence speed of $\sequence{\As^{\delta_n}_{\!*}}_{n\in\N}$ to $\As$ is \emph{fully determined} by the convergence speed of $\sequence{\Asb^{\delta_n}}_{n\in\N}$ to $\Asb$. Thus, for any discretization $\Asb^\delta$ of $\Asb$, we can construct an according discretization of the completion $\As$ just by replacing the inner product.

\subsection{Suitable test spaces}\label{sec:discrete-test-space}

Now, having a discretization $\As^\delta_{\!*}$ of $\As$ at hand, we could continue with suitable test spaces. However, recalling Definition \ref{def: discretization} v), we need to construct $(\Ts^{\delta_n})_{n\in\N}$ such that $\B \in \Lis(\As^{\delta_n}_{\!*}, [\Ts^{\delta_n}]')$ for all $n\in \N$. 
It is not difficult to show that $c \leq \norm{\B}_{\cL(\As^{\delta_n}_{\!*},[\Ts^{\delta_n}]')} \leq 1\leq \norm{\B^{-1}}_{\cL([\Ts^{\delta_n}]',\As^{\delta_n}_{\!*})} < \infty$ for all $n\in\N$, if $(\Asb^{\delta_n},\Ts^{\delta_n})_{n\in\N}$ is a nested discretization strategy for $\Bb$, where the constant is given by $c \deq \norm{\Bb}_{\cL(\Asb^{\delta_1},[\Ts^{\delta_1}]')}{\norm{\Bb}^{-1}_{\cL(\Asb,\Ts')}}$. This means that $(\B:\As^{\delta_n}_{\!*} \to [\Ts^{\delta_n}]')_{n\in\N}$ is uniformly bounded (but not necessarily uniformly stable). However, uniformly boundedness is w.r.t.\ the norm induced by the \enquote{extended} inner product
\begin{equation*}
    \inner{\cdot,\cdot}_{\As} \overset{\eqref{eq: norm X = Bu}}{\deq} \inner{\B \cdot, \B \cdot}_{\Ts'} = \inner{R_{\Ts}^{-1}\B \cdot, R_{\Ts}^{-1}\B \cdot}_{\Ts},
\end{equation*}
which is not computable since we can \emph{not} evaluate $\inner{\cdot,\cdot}_{\As}$ numerically. This is due to the fact that we can not compute the inverse Riesz operator $R_\Ts^{-1}: \Ts'\to\Ts$ as \eqref{eq: riesz operator} would amount the \emph{infinite-dimensional} test space $\Ts$. This also explains why the \enquote{intermediate} space $\As^\delta_{\!*} = (\Asb^\delta,\inner{\cdot,\cdot}_{\As})$ is numerically infeasible.

\subsection{Discretization of the inner product}\label{sec:discrete-trial-product}
We continue by approximating the \enquote{extended} inner product $\inner{\cdot,\cdot}_{\As}$. To this end, the inverse Riesz operator $R_\Ts^{-1}$ is approximated by some $R_{\Ts^{\delta}}^{-1}:  \Ts'\to \Ts^{\delta}$ (see \Cref{notation: extension/restriction}), for any discretization $\Ts^\delta$ of $\Ts$. Then,  we define the \emph{discrete inner product} $\inner{\cdot,\cdot}_{\As,\delta} : \As\times\As\ra\F$ by
\begin{equation}\label{eq: discret product}
    \inner{\cdot,\cdot}_{\As,\delta} \deq \inner{\B\,\cdot,\B\,\cdot}_{[\Ts^{\delta}]'} = \inner{R_{\Ts^{\delta}}^{-1}\B \,\cdot, R_{\Ts^{\delta}}^{-1}\B \,\cdot}_{\Ts},
\end{equation}
and the arising \emph{discrete trial space} by
\begin{equation}\label{eq: discrete trial space}
    \As^{\delta} \deq (\Asb^{\delta},\inner{\cdot,\cdot}_{\As,\delta}).
\end{equation}
It remains to check, whether $\As^{\delta}$ is a Hilbert space and if the discrete inner product $\inner{\cdot,\cdot}_{\As,\delta}$ is a good approximation of the continuous one $\inner{\cdot,\cdot}_{\As}$.

\begin{lemma}\label{lm: discrete hilbert space}
    Let $\Asb^\delta$ and $\Ts^{\delta}$ be a discretization of $\Asb$ and $\Ts$, respectively, such that $\Bb: \Asb^\delta \ra [\Ts^{\delta}]'$ is injective. Then  $\inner{\cdot,\cdot}_{\As,\delta}$ is a positive semidefinite sesquilinear form on $\As$ and an inner product on $\Asb^\delta$. In particular, $\As^{\delta}$ is a Hilbert space.
\end{lemma}
\begin{proof}
    Since $R_{\Ts^{\delta}}^{-1}$ and $\B$ are linear and $\inner{\cdot,\cdot}_{\Ts}$ is an inner product on $\Ts$, it is easy to see, that \eqref{eq: discret product} is a positive semidefinite sesquilinear form on $\As$. Next, we note, that $A \deq R_{\Ts^{\delta}}^{-1} \Bb : \Asb^\delta \ra \Ts^{\delta}$ is a linear operator between finite-dimensional spaces and can thus be represented by a matrix $\mat{A} \in \F^{\dim(\Ts^{\delta}) \times \dim(\Asb^\delta)}$. As $R_{\Ts^{\delta}}^{-1}$ is bijective and $\Bb : \Asb^\delta \ra [\Ts^{\delta}]'$ is injective by assumption, we conclude, that $A$ is injective, i.e., $\rank(\mat{A}) = \dim(\Asb^\delta)$ and $\dim(\Asb^\delta) \leq \dim(\Ts^{\delta})$.
    Analogously, the inner product $\inner{\cdot,\cdot}_\Ts$ restricted to $\Ts^{\delta}$ can be represented by a positive, hermitian matrix $\mat{\Ts} \in \F^{\dim(\Ts^{\delta}) \times \dim(\Ts^{\delta})}$ and hence, we can represent \eqref{eq: discret product} by a matrix $\mat{\As} \deq \mat{A}^H \mat{\Ts}\, \mat{A} \in  \F^{\dim(\Asb^\delta) \times \dim(\Asb^\delta)}$. Thereby, $\mat{\As}$ is positive, hermitian and has full rank as $\mat{A}$ and $\mat{V}$ have full rank, $\dim(\Asb^\delta) \leq \dim(\Ts^{\delta})$ and $\mat{V}$ is positive and hermitian. Thus, $\mat{\As}$ (and hence \eqref{eq: discret product}) defines an inner product on $\Asb^\delta$. This completes the proof as any finite-dimensional inner product space is a Hilbert space.
\end{proof}
\begin{remark}[Relation to DPG and minimal residual methods]\label{rm: dpg}
    The norm induced by \eqref{eq: discret product} is the \emph{energy norm} of the discontinuous Petrov--Galerkin (DPG) method in \cite{DemkowiczGopalakrishnan2011,DemkowiczGopalakrishnan2025}, i.e., the dual norm of the residual in $[\Ts^\delta]'$. Hence, \eqref{eq: abstract discrete problem} can be interpreted as a minimal residual method, whose solution coincides with the Petrov--Galerkin solution as $\Bb:\Asb^\delta\to[\Ts^\delta]'$ is bijective; this approach is also used in \cite{HinzeKahleStahl2026} for model reduction of parabolic problems. In contrast to DPG, where an enriched broken test space allows for an element-wise application of $R_{\Ts^\delta}^{-1}$ \cite{GopalakrishnanQiu2014,CarstensenDemkowiczGopalakrishnan2016}, we keep a standard test space of the same dimension, so that the linear system remains unchanged. If $\Ts^\delta$ is not rich enough, it can adaptively be enriched  \cite{GantnerSmeetsStevenson2026}.
\end{remark}
\begin{lemma}\label{lm: convergence discrete norm}
    Let $(\Ts^{\delta_n})_{n\in\N}$ be a suitable discretization strategy for $\Ts$, then it holds for all $n\in\N$ and all $\bar{u}\in\As$, that
    \begin{equation*}
        \norm{\bar{u}}_{\As,\delta_n} \leq \norm{\bar{u}}_{\As},\qquad
        \lim_{n\to\infty} \norm{\bar{u}}_{\As,\delta_n} = \norm{\bar{u}}_{\As},
    \end{equation*}
    i.e., $\norm{\cdot}_{\As,\delta}$ approximates $\norm{\cdot}_{\As}$ arbitrarily well from below, provided a sufficiently fine discretization $\Ts^{\delta}$ is chosen. 
\end{lemma}
\begin{proof}
By definition \crefl{eq: norm X = Bu,eq: discret product} holds $\norm{\cdot}_{\As} \deq \norm{\B\cdot}_{\Ts'}$ and $\norm{\cdot}_{\As,\delta_n} \deq \norm{\B\cdot}_{[\Ts^{\delta_n}]'}$, respectively. Thus, let $f\in \Ts'$ be arbitrary but fixed. The first inequality is almost trivial, as $\Ts^{\delta_n}$ is a discretization of $\Ts$ for all $n\in\N$, i.e., $\Ts^{\delta_n} \subset \Ts$ and hence $\norm{f}_{[\Ts^{\delta_n}]'} \leq \norm{f}_{\Ts'}$. Now, regarding the second statement, as $(\Ts^{\delta_n})_{n\in\N}$ is a suitable discretization strategy, it holds $\lim_{n\to\infty} \cR_{\Ts^{\delta_n}} v = v$ w.r.t. $\norm{\cdot}_{\Ts}$ for all $v \in \Ts$ (with $\cR_{\Ts^{\delta_n}}$ denoting the restriction from \Cref{notation: extension/restriction}) and hence $\lim_{n\to\infty} \norm{f}_{[\Ts^{\delta_n}]'} \geq \norm{f}_{\Ts'}$ by
\begin{equation*}
    \lim_{n\to\infty} \norm{f}_{[\Ts^{\delta_n}]'}
    \geq \lim_{n\to\infty} \frac{\abs{\pairing{f,\cR_{\Ts^{\delta_n}} v}{\Ts}}}{\norm{\cR_{\Ts^{\delta_n}} v}_\Ts} 
    = \frac{\abs{\pairing{f,v}{\Ts}}}{\norm{v}_\Ts} \qquad \forall v\in\Ts,
\end{equation*}
which completes the proof.
\end{proof}
\begin{remark}\label{rm: converse norm inequality}
    The converse estimate, i.e.,  $\norm{u^\delta}_{\As} \leq C \norm{u^\delta}_{\As,\delta}$ for all $u^\delta\in\Asb^\delta$, uniformly in $\delta$, is equivalent to the uniform inf-sup stability of the operator $\B:\As^\delta_{\!*}\to[\Ts^\delta]'$ and does not hold without additional assumptions. For parabolic problems, it is related to the discrete stability analysis in \cite{Steinbach2015} and holds, e.g., on tensor-product meshes if the $L^2$-projection is $H^1$-stable \cite{TantardiniVeeser2016}.
\end{remark}

\subsection{Stability}\label{sec: disc-stability}
With all these preparations at hand, we can now show that a suitable discretization strategy is optimally stable, using the above discretization of the inner product.
\begin{lemma}\label{lm: discrete problem+norm stable}
    Let $(\Asb^{\delta_n},\Ts^{\delta_n})_{n\in\N}$ be a discretization strategy for $\Bb$ and define $\As^{\delta_n}$ as in \crefl{eq: discrete trial space}, then 
    \begin{equation*}
        \norm{\B}_{\cL(\As^{\delta_n},[\Ts^{\delta_n}]')} = \norm{\B^{-1}}_{\cL([\Ts^{\delta_n}]',\As^{\delta_n})} = 1 \qquad \forall n\in\N,
    \end{equation*}
    i.e., the discrete problem \crefl{eq: abstract discrete problem} is uniformly optimally stable.
\end{lemma}
\begin{proof}
First, as $(\Asb^{\delta_n},\Ts^{\delta_n})_{n\in\N}$ is a discretization strategy for $\Bb$, the inverse $\Bb^{-1}:[\Ts^{\delta_n}]' \to \Asb^{\delta_n}$ exists and coincides with $\B^{-1}:[\Ts^{\delta_n}]' \to \Asb^{\delta_n}$ by $\Asb^{\delta_n} \subset \Asb  \subseteq \As$ for all $n\in\N$. Then, the statement follows by a direct calculation using the definition of the operator norm $\cL(\Ase,\Tse')$ and the definition of the discrete inner product \crefl{eq: discret product}.
\end{proof}

\begin{remark}\label{rm: different norm resolutions}
    In the above \Cref{lm: discrete problem+norm stable}, we used the same space $\Ts^\delta$ to discretize i) the operator $\B$ \emph{and} ii) the inner product $\inner{\cdot,\cdot}_{\As,\delta}$. This is not necessary, we  could also equip $\As^\delta$ with an inner product based on a different discretization $\Ts^{\tilde\delta}$ of $\Ts$ with $\Ts^{\delta} \subseteq \Ts^{\tilde\delta}$, i.e., $\As^\delta \deq (\Asb^\delta,\inner{\cdot,\cdot}_{\As,\tilde\delta})$. In this case, the optimal stability in \Cref{lm: discrete problem+norm stable} is no longer true, as we only have 
    \begin{equation*}
        0 < c \leq \norm{\B}_{\cL(\As^{\delta_n},[\Ts^{\delta_n}]')} \leq 1\leq \norm{\B^{-1}}_{\cL([\Ts^{\delta_n}]',\As^{\delta_n})} < \infty\quad \forall n\in\N,\qquad
        c \deq \frac{\norm{\Bb}_{\cL(\Asb^{\delta_1},[\Ts^{\delta_1}]')}}{\norm{\Bb}_{\cL(\Asb,\Ts')}},
    \end{equation*}
    i.e., uniform boundedness of $\B$, but no uniform stability. This is the reason, why we restrict ourselves to the same discrete space $\Ts^\delta$ for both, as this comes with the advantage of \Cref{lm: discrete problem+norm stable}.  Also from a practical point of view, there is no reason to discretize the norm with a higher resolution than the discrete system. Note that this differs from the realization of the DPG method, where the enriched test space is used for \emph{both} the operator and the norm, leading to a rectangular minimal residual system, whose stability is ensured by a Fortin operator \cite{GopalakrishnanQiu2014}. 
\end{remark}

\subsection{Comparison of the discrete problems}
We are now going to compare the \enquote{straightforward} discrete problem, i.e., 
\begin{equation}\label{eq: discrete system (not extended)}
    \text{seek } u^\delta_* \in\Asb^\delta \equiv (\Asb^\delta,\inner{\cdot,\cdot}_{\Asb}) \quad:\quad \Bb u^\delta_* = f\text{ in } [\Ts^\delta]',
\end{equation}
of the initial (not well-posed) problem \crefl{eq:operator-equation}, with the one resulting by completion and using the above discretization of the inner product, i.e., the discretization \crefl{eq: abstract discrete problem} of the well-posed extended problem \crefl{eq:well-posed operator-equation}, which reads 
\begin{equation}\tag{\ref*{eq: abstract discrete problem}}
    \text{seek } \bar{u}^\delta_* \in\As^\delta \equiv (\Asb^\delta,\inner{\cdot,\cdot}_{\As,\delta}) \quad:\quad \B \bar{u}^\delta_* = f\text{ in } [\Ts^\delta]'.
\end{equation}
As $\Asb^\delta = \As^\delta$ in the sense of sets, and $\B\vert_{\Asb} = \Bb$, we can replace $\B$ in \crefl{eq: abstract discrete problem} by $\Bb$. Hence, \crefl{eq:operator-equation} and \crefl{eq:well-posed operator-equation} lead to exactly the \emph{same discrete  problem}. The only difference is the inner product used on the trial space, i.e., we \emph{measure the error in a different norm}. This means that
\begin{compactitem}
    \item the discrete solutions of \crefl{eq: discrete system (not extended),eq: abstract discrete problem} coincide, i.e., $u^\delta_* = \bar{u}^\delta_*$, but 
    \item  the approximation error does not, $\norm{u_* - u^\delta_*}_{\Asb}$ for \crefl{eq: discrete system (not extended)} compared to $\norm{\bar{u}_* - \bar{u}^\delta_*}_{\As}$ for \crefl{eq: abstract discrete problem} (with the former not even being well-defined, as the solution $u_* \in \Asb$ of \crefl{eq:operator-equation} does not need to exist).
\end{compactitem}
Using a different norm apparently (only) changes the interpretation of the solution. Determining the solution itself can be done by using any discretization, software  or code designed to solve \crefl{eq: discrete system (not extended)}. Thus, from a practical point of view, transitioning an already existing software for \crefl{eq: discrete system (not extended)} to \crefl{eq: abstract discrete problem} is exceptionally easy. However, the introduced framework allows to use \crefl{eq: abstract discrete problem} to analyze stability (\S\crefl{sec: disc-stability}) and well-posedness (\S\crefl{sec: wellposedness}) in \S\crefl{ch: applications} and  model reduction (\S\crefl{sec: modred wave})  below.

\subsection{Numerical realization}
We finish the derivation of the discrete system by indicating the setup of the algebraic system to be solved. To this end, let $\Asb^\delta$ and $\Ts^\delta$ be two discretizations of $\Asb$ and $\Ts$, respectively, such that $\Bb: \Asb^\delta \to [\Ts^\delta]'$ is bijective. Due to the bijectivity, $\Asb^\delta$ and $\Ts^\delta$ have the same dimension, and we write $\cN \deq \dim(\Asb^\delta) = \dim(\Ts^\delta)$. Furthermore, denote by  $\Xi^\delta \deq \set{\xi^\delta_1,\dots,\xi^\delta_{\cN}}$ and $\Psi^\delta \deq \set{\psi^\delta_1,\dots\psi^\delta_{\cN}}$ bases of $\Asb^\delta$ and $\Ts^\delta$, respectively, i.e.,
\begin{equation*}
    \Asb^\delta = \spann\set{\xi^\delta_1,\dots,\xi^\delta_{\cN}},\qquad
    \Ts^\delta = \spann\set{\psi^\delta_1,\dots,\psi^\delta_{\cN}}.
\end{equation*}%
Then, we define the discrete inner product matrices $\mat{\Asb}^\delta,\mat{\As}^{\delta},\mat{\Ts}^\delta \in \R^{\cN\times\cN}$ on $\Asb^\delta, \As^{\delta}, \Ts^\delta$, the discrete operator matrix $\mat{\Bb}^\delta \in \R^{\cN\times\cN}$ of $\Bb:\Asb^\delta \to [\Ts^\delta]'$ and the discrete functional vector $\vec{f}^\delta \in \R^{\cN}$ of $f\in \Ts'$ for $i,j=1\dots,\cN$ by $\brackets{\mat{\Asb}^\delta}_{j,i} \deq \inner{\xi^\delta_i,\xi^\delta_j}_{\Asb}$, $   \brackets{\mat{\As}^{\delta}}_{j,i} \deq \inner{\xi^\delta_i,\xi^\delta_j}_{\As,\delta}$, $\brackets{\mat{\Ts}^\delta}_{j,i} \deq \inner{\psi^\delta_i,\psi^\delta_j}_{\Ts}$, $\brackets{\mat{\Bb}^\delta}_{j,i} \deq \pairing{\Bb \xi^\delta_i,\psi^\delta_j}{\Ts}$ and $\brackets{\vec{f}^\delta}_{j} \deq \pairing{f,\psi^\delta_j}{\Ts}$ respectively. Furthermore, for $u^\delta \in \Asb^\delta$, we denote by $\vec{u}^\delta \in\R^{\cN}$ its unique expansion coefficients, i.e., 
\begin{equation*}
    u^\delta = \sum_{i=1}^{\cN} \brackets{\vec{u}^\delta}_{i}\, \xi^\delta_i,
\end{equation*}
with an analogous notation $\vec{v}^\delta \in \R^{\cN}$ for $v^\delta \in\Ts^\delta.$ Then, the arising linear system for both \crefl{eq: discrete system (not extended),eq: abstract discrete problem} read $\mat{\Bb}^\delta \vec{u}^\delta_* = \vec{f}^\delta$ with the inner products on $\Asb^\delta, \As^{\delta}$ and $\Ts^\delta$ being equivalent to the vector-matrix-vector multiplications $\inner{u^\delta, w^\delta}_{\Asb} = (\vec{u}^\delta)^H \mat{\Asb}^\delta \vec{w}^\delta$, $\inner{u^\delta, w^\delta}_{\As,\delta} = (\vec{u}^\delta)^H \mat{\As}^\delta \vec{w}^\delta$ and $\inner{v^\delta, z^\delta}_{\Ts} = (\vec{v}^\delta)^H \mat{\Ts}^\delta \vec{z}^\delta$ for all $u^\delta,w^\delta \in \Asb^\delta$ and all $v^\delta,z^\delta \in \Ts^\delta$, where the superscript \enquote{$H$} denotes the hermitian transposed. Since the  matrix representation of the discrete inverse Riesz operator $R_{\Ts^{\delta}}^{-1}: [\Ts^{\delta}]' \to \Ts^{\delta}$ is given by $(\mat{\Ts}^{\delta})^{-1}$, we get from \crefl{eq: discret product} that the discrete inner product matrix on $\As^{\delta}$ reads $\mat{\As}^{\delta} = (\mat{\Bb}^{\delta})^H (\mat{\Ts}^{\delta})^{-1} \mat{\Bb}^{\delta}$, i.e., the normal-equation matrix of the minimal residual formulation, cf.\ \Cref{rm: dpg}. 

\section{Examples and numerical experiments}\label{ch: applications}
In this section, we are going to apply the above general framework to the wave equation and the Stokes problem along with results of our numerical examples. The choice of these examples is due to the fact that (i) a well-posed variational formulation for the wave equation cannot be derived following the standard route of integration by parts and (ii) the Stokes problem itself is well-posed, but a \enquote{too easy} discretization might be instable. In both cases, we want to elaborate the effect of the completion-and-extension approach.

\subsection{Preparation and notation}
We start by collecting notation concerning function spaces and discretizations.

\subsubsection{Sobolev and Lebesgue-Bochner spaces}
For a Hilbert space $\Ase$ and a domain $\cD \subset \R^d$, $d\in\set{1,\dots,4}$ (which could also be a time interval $I$, a domain in space $\Omega$ or a space-time domain $Q$), we denote by $L^2(\cD;\Ase)$, $H^1(\cD;\Ase)$ and $H^1_0(\cD;\Ase)$ the  Lebesgue-Bochner, Sobolev-Bochner and zero-trace Sobolev-Bochner Hilbert space (see, e.g., \cite{HytoeNVW2016} for an introduction to Bochner spaces), endowed with the inner product $\inner{u,v}_{L^2(\cD;\Ase)} \deq \bintegral{\cD}{}{\,\inner{u(x),v(x)}_{\Ase}}{x}$, $\inner{u,v}_{H^1(\cD;\Ase)} \deq \inner{u,v}_{L^2(\cD;\Ase)} + \inner{\nabla u,\nabla v}_{L^2(\cD;\Ase)}$ and $\inner{u,v}_{H^1_0(\cD;\Ase)} \deq \inner{\nabla u,\nabla v}_{L^2(\cD;\Ase)}$, respectively. 
Further, we denote by $H^{-1}(\cD;\Ase) \deq [H^1_0(\cD;\Ase')]'$ the \emph{outer} dual space of $H^1_0(\cD;\Ase)$ (in contrary to the \emph{inner} dual space $H^1_0(\cD;\Ase')$ and the \emph{actual} dual space $[H^1_0(\cD;\Ase)]' \cong H^{-1}(\cD;\Ase')$).

Recall that, for a time interval $I \deq (0,T) \subset \R$, it holds $H^1(I;\Ase)\hookrightarrow C(\overbar{I};\Ase)$ by \cite[Proposition II.5.11]{BoyerF2013}, i.e., point evaluations $u(t) \in \Ase$, $t\in\overbar{I}$ are well-defined for $u\in H^1(I;\Ase)$, thus we can define the Hilbert spaces with left and right end point homogeneous conditions as
\begin{gather*}
    H^1_{0,}(I;\Ase) \deq \set{u\in H^1(I;\Ase)\,:\,u(0)=0},\qquad
    H^1_{,0}(I;\Ase) \deq \set{u\in H^1(I;\Ase)\,:\,u(T)=0},
\end{gather*}
endowed with the inner product $\inner{\cdot,\cdot}_{H^1_0(I;\Ase)}$, with the indices \enquote{$0,$} and \enquote{$,0$} denoting homogeneous initial conditions $u(0)=0$ and homogeneous terminal conditions $u(T)=0$, respectively. 
We write $L^2(\Omega)$, $H^1(\Omega)$, $H^1_0(\Omega)$, $H^{-1}(\Omega)$, $H^1_{0,}(I)$ and $H^1_{,0}(I)$ when $\Ase=\R$. 
Finally, for any two Hilbert spaces $\Ase,\Tse$, we define the inner product on the intersection $\Ase\cap\Tse$ by $\inner{\cdot,\cdot}_{\Ase\cap\Tse} \deq \inner{\cdot,\cdot}_{\Ase} + \inner{\cdot,\cdot}_{\Tse}$, thus forming again a Hilbert space.

\subsubsection{Discretizations}\label{Subsec:Discretizations}
For simplicity, we restrict ourselves to the $d$-dimensional unit-cube $\Omega \subset (0,1)^d$. Let $n = (n_1,\dots,n_d)\in\N^d$ denote the number of intervals per dimension, i.e., the step-size $\delta=(\delta_1,\dots,\delta_d)\in \R_{>0}^d$ is given by $\delta_i = \frac{1}{n_i}$ per dimension. Then, we define the set of \emph{$\delta$-equidistant grid-points} by $\Omega^\delta \deq \set{x\in\Omega \,:\, x_i = k_i\delta_i,\,k_i=0,\dots,n_i,\, i=1,\dots,d}$. 

We call a family $\cT^\delta$ of open subsets of $\Omega$ a \emph{mesh} of $\Omega$, if $\bigcup_{T\in\cT^\delta} \overbar{T}=\overline{\Omega}$ and $T_1\cap T_2=\emptyset$ for all $T_1\neq T_2\in\cT^\delta$. We call $\cT^\delta$ an \emph{$\delta$-equidistant triangular mesh} of $\Omega$, denoted by $\cT^\delta_\triangle$, if every element $T\in\cT^\delta$ is a $d$-dimensional triangle/simplex and all its vertices are in $\Omega^\delta$, i.e., $\overbar{T} = \conv\set{x_0,\dots,x_d}$ for some $x_0,\dots,x_d\in\Omega^\delta$ and $\conv$ denoting the convex hull. We call $\cT^\delta$ an \emph{$\delta$-equidistant rectangular mesh} of $\Omega$, denoted by $\cT^\delta_\square$, if every element $T\in\cT^\delta$ is a $d$-dimensional rectangle and all its vertices are in $\Omega^\delta$.

Further, for $k\in\R$, we denote by $\PolP^k(\Omega) \deq \set{x^\alpha\vert_\Omega\,:\, \abs{\alpha}\leq k}$ the \emph{polynomial space of total-degree $k$} and by $\PolQ^k(\Omega) \deq \set{x^\alpha\vert_\Omega\,:\, \max\set{\alpha}\leq k}$ the \emph{polynomial space of partial-degree $k$}, using multi-index notation $\R^d\ni x \mapsto x^\alpha\deq x_1^{\alpha_1}\cdot\dots\cdot x_d^{\alpha_d} \in\R$ for $\alpha\in\N_0^d$. Then, for a mesh $\cT^\delta$, we define the \emph{(continuous) broken total-degree and partial-degree polynomial spaces} by
\begin{alignat*}{3}
    \PolP^k(\cT^\delta) & := \set{u \in L^2(\Omega):u\vert_T\in \PolP^k(T)\,\forall T\in \cT^\delta},\qquad
    &\PolP^k_{\mathrm{C}}(\cT^\delta) &:= \PolP^k(\cT^\delta) \cap C(\Omega), \\
    \PolQ^k(\cT^\delta) & := \set{u \in L^2(\Omega):u\vert_T\in \PolQ^k(T)\,\forall T\in \cT^\delta},\qquad
    &\PolQ^k_{\mathrm{C}}(\cT^\delta) &:= \PolQ^k(\cT^\delta) \cap C(\Omega),
\end{alignat*}
respectively.
Thereby, $\PolP^k_{\mathrm{C}}(\cT^\delta_\triangle)$ and $\PolQ^k_{\mathrm{C}}(\cT^\delta_\square)$ are often called \emph{Lagrange spaces} while $\PolP^k(\cT^\delta_\triangle)$ and $\PolQ^k(\cT^\delta_\square)$ are called \emph{discontinuous Galerkin spaces}.

 \subsection{The wave equation}\label{sec: wave equation}
For a time-interval $I \deq (0,1)$ and a spatial domain $\Omega\in\R^d$, we shall denote the space-time domain $Q\deq I\times \Omega$ and consider the wave equation to find $u:Q\ra \R$ such that
\begin{equation}\label{eq: pointwise wave}
    \partial_{tt} u - \Delta_{x} u = f_\circ\text{ in $Q$,}\qquad
    u(0) = u_0 \text{ in $\Omega$,}\qquad
    \partial_t u(0) = u_1 \text{ in $\Omega$,}\qquad
    u = g\text{ on $I \times \partial\Omega$},
\end{equation}
for some given right-hand side $f_\circ: Q\ra\R$, initial value $u_0: \Omega \ra \R$, initial velocity $u_1:\Omega \ra \R$ and boundary condition $g : I  \times \partial\Omega \ra \R$. Applying some homogenization if needed, we assume without loss of generality, that $u_0\equiv 0$ and $g \equiv 0$.

Then, following \cite[\S3.3.2]{FeuerLSU2026}, the weak variational formulation \crefl{eq:operator-equation} of \crefl{eq: pointwise wave} arising by one integration by parts in space and time as well as its well-posed extension \crefl{eq:well-posed operator-equation} are defined as in \S\crefl{sec: part I} using
\begin{subequations}\label{eq: weak wave data}
\begin{align}\label{eq: weak wave data:a}
    &\Asb \deq H^1_{0,}(I;L^2(\Omega)) \cap L^2(I;H^1_0(\Omega)),\quad
    \Ts \deq H^1_{,0}(I;L^2(\Omega)) \cap L^2(I;H^1_0(\Omega)),\quad
    \Tsp \deq L^2(Q),\\
    \label{eq: weak wave data:b}
    &\pairing{\Bb u,v}{\Ts} \deq -\inner{\partial_t u, \partial_t v}_{L^2(Q)} + \inner{\nabla_x u,\nabla_x v}_{L^2(Q)},\quad
    \pairing{f,v}{\Ts} \deq \inner{f_\circ,v}_{L^2(Q)} + \inner{u_1,v(0)}_{L^2(\Omega)},
\end{align}
\end{subequations}
for all $u\in \Asb$ and all $v\in\Ts$. Thus, the inner products read $\inner{\cdot,\cdot}_\Asb \equiv \inner{\cdot,\cdot}_\Ts \equiv \inner{\partial_t\cdot,\partial_t\cdot}_{L^2(Q)} + \inner{\nabla_x\cdot,\nabla_x\cdot}_{L^2(Q)}$. For later reference, we denote these two variational formulations  by
\begin{subequations}\label{eq: both weak wave}
    \refstepcounter{equation}\label{eq: weak wave}
    \refstepcounter{equation}\label{eq: well-posed weak wave}
    \begin{equation}\tag{\ref*{eq: both weak wave}}
        \text{\crefl*{eq: weak wave}} \deq \text{\crefl{eq:operator-equation} using \crefl{eq: weak wave data}}\qquad\qquad
        \text{\crefl*{eq: well-posed weak wave}} \deq \text{\crefl{eq:well-posed operator-equation} using \crefl{eq: weak wave data}.}
    \end{equation}
\end{subequations}
As in \crefl{eq:operator-equation,eq:well-posed operator-equation}, we denote the solution of \crefl{eq: weak wave,eq: well-posed weak wave} by $u_*$ and $\bar{u}_*$, respectively. 
It is well-known, that \crefl{eq: weak wave} is \emph{not well-posed}, i.e., $\Bb:\Asb\to\Ts'$ is not an isomorphism, see e.g.\ \cite[Theorem 1.1]{SteinbachZank22}. In fact, there only exists a solution $u_*$ of \crefl{eq: weak wave} for all $f\in L^2(Q)$ but not for all $f\in V'$. Hence, considering the well-posed formulation \crefl{eq: well-posed weak wave} instead is crucial.

\subsubsection{Space-time discretization}
As we are interested in the numerical investigation of stability and well-posedness, we may restrict ourselves to the univariate case $d=1$ on $\Omega=(0,1)$. We also performed some experiments in higher dimensions but with very similar results. Hence, for $d=1$, let $n_t, n_x\in\N$ be the number of temporal and spatial intervals, respectively, and define the space-time mesh resolution by $\delta \deq (\Delta t, h)$ with $\Delta t \deq \frac{1}{n_t}$ and $h\deq \frac{1}{n_x}$. Then, let $\cT^\delta_\triangle$ be a $\delta$-equidistant triangular mesh of $Q$, and define the discrete spaces by $\Asb^\delta \deq \Asb \cap \PolP^1_{\mathrm{C}}(\cT^\delta_\triangle)$ as well as $\Ts^\delta \deq \Ts \cap \PolP^1_{\mathrm{C}}(\cT^\delta_\triangle)$. Thus, the dimension of the discrete spaces read $\cN \deq \dim(\Asb^\delta) = \dim(\Ts^\delta) = n_t(n_x-1)$. With $\Asb^\delta$ and $\Ts^\delta$ at hand, the discretizations of \crefl{eq: weak wave,eq: well-posed weak wave} are given by \crefl{eq: discrete system (not extended)} and \crefl{eq: abstract discrete problem}, respectively, and are denoted for later reference by
\begin{subequations}\label{eq: both discrete weak wave}
    \refstepcounter{equation}\label{eq: discrete weak wave}
    \refstepcounter{equation}\label{eq: discrete well-posed weak wave}
    \begin{equation}\tag{\ref*{eq: both discrete weak wave}}
        \text{\crefl*{eq: discrete weak wave}} \deq \text{\crefl{eq: discrete system (not extended)} using \crefl{eq: weak wave} and $\Asb^\delta,\Ts^\delta$}\qquad\qquad
        \text{\crefl*{eq: discrete well-posed weak wave}} \deq \text{\crefl{eq: abstract discrete problem} using \crefl{eq: well-posed weak wave} and $\Asb^\delta,\Ts^\delta$.}
    \end{equation}
\end{subequations}
As in \crefl{eq: discrete system (not extended)} and \crefl{eq: abstract discrete problem}, we denote the (coinciding) solutions of \crefl{eq: discrete weak wave,eq: discrete well-posed weak wave} by $u_*^\delta$ and $\bar{u}_*^\delta$, respectively.
For the discrete systems \crefl{eq: both discrete weak wave} to be well-posed, the resolution $\delta$ has to satisfy the CFL condition $\frac{h}{\Delta t} \geq 1$. Thus, we use an equal resolution in space and time $\Delta t \equiv h$, i.e., $\delta \deq (\frac{1}{n},\frac{1}{n})$.

\subsubsection{(Uniform) stability and approximation of the norm}\label{sec: stability}
We start by quantitatively investigating the approximation of the norm. Recall from \Cref{sec:discrete-trial-product} that we used the same discretization parameters $(\delta_n)_{n\in\N}$ for the test space and the discretization of the extended inner product. However, as we pointed out in \Cref {rm: different norm resolutions}, this is not strictly necessary, we could also use some  $(\delta_n)_{n\in\N}$ for the test space and some different $(\tilde\delta_n)_{n\in\N}$ for the inner product.

In order to investigate the effect of such a different discretization, we consider the discretizations $\delta_n \deq (\frac{1}{n},\frac{1}{n})$ and $\tilde\delta_n \deq (\frac{1}{rn},\frac{1}{rn})$ for $n,r\in\N$, and define
\begin{equation*}
    \As^{\delta_n}_{\!\tilde\delta_n} \deq (\Asb^{\delta_n}, \inner{\cdot,\cdot}_{\As,\tilde\delta_n}).
\end{equation*}
In particular, we obtain $\delta_n = \tilde\delta_n$ and $\As^{\delta_n} = \As^{\delta_n}_{\!\tilde\delta_n}$ if $r=1$.

In \Cref{fig: continuity}, we depict   $\norm{\B}_{\cL(\As^{\delta_n}_{\!\tilde\delta_n},[\Ts^{\delta_n}]')}$ (left) and $\norm{\B^{-1}}_{\cL([\Ts^{\delta_n}]', \As^{\delta_n}_{\!\tilde\delta_n})}$ (right) over $n$ for different $r$. We clearly see the convergence of the norm of $\B$ as $n\to\infty$ for different values of $r$. We also see that $\norm{\B}_{\cL(\As^{\delta_n}_{\!\tilde\delta_n},[\Ts^{\delta_n}]')} = \norm{\B^{-1}}_{\cL([\Ts^{\delta_n}]', \As^{\delta_n}_{\!\tilde\delta_n})} = 1$ in the special case $r=1$. For the norm of the inverse operator $\B^{-1}$, we see that the norm increases as $n\to\infty$ for $r>1$. Hence, -- for a fixed value of $r$ -- we obtain uniform boundedness of $\norm{\B}_{\cL(\As^{\delta_n}_{\!\tilde\delta_n},[\Ts^{\delta_n}]')}$, but unboundedness of $\norm{\B^{-1}}_{\cL([\Ts^{\delta_n}]', \As^{\delta_n}_{\!\tilde\delta_n})}$ for $r\neq 1$, which strongly indicated that $\delta_n = \tilde\delta_n$ should be chosen to get stability.

Finally, we also observe that $\norm{\B}_{\cL(\As^{\delta_n}_{\!\tilde\delta_n},[\Ts^{\delta_n}]')} \leq 1 \leq \norm{\B^{-1}}_{\cL([\Ts^{\delta_n}]', \As^{\delta_n}_{\!\tilde\delta_n})}$, thus completing the validation of our theoretic findings in \S\crefl{sec: stability}.

\begin{figure}[htb!]
    \centering
    \inputplot{legend_stability}\\[0.5ex]
    \inputplotrow[ratio=0.6]{\textwidth}{continuity,stability}
    \caption{Operator norms $\norm{\B}_{\cL(\As^{\delta_n}_{\!\tilde\delta_n},[\Ts^{\delta_n}]')}$ (left) and $\norm{\B^{-1}}_{\cL([\Ts^{\delta_n}]', \As^{\delta_n}_{\!\tilde\delta_n})}$ (right) over $n$ using the discretizations $\delta_n \deq (\frac{1}{n},\frac{1}{n})$ and $\tilde\delta_n \deq (\frac{1}{rn},\frac{1}{rn})$ for different $r$. 
    }
    \label{fig: continuity}
\end{figure}

\subsubsection{Well-posedness -- only the completed and extended discretization converges}\label{sec: wellposedness}
Next, we compare the \enquote{straightforward} discretization with the \enquote{extended} one. In order to do so, we need to construct an example with a solution in such a way that we can expect the standard approach to fail. This means, we need to consider a solution with low regularity.

To this end, consider the wave equation \crefl{eq: pointwise wave} for $d=1$, $\Omega=(0,1)$ with $f_\circ\equiv u_0\equiv g \equiv 0$ and $u_1(x) \deq \abs{x}^{-\frac{3}{4}}$, $x\in\Omega$. As $u_1 \in H^{-1}(\Omega)\setminus L^2(\Omega)$, it holds $f \in V'\setminus L^2(Q)$. As a consequence, the extended formulation \crefl{eq: well-posed weak wave} possesses a solution $\bar{u}_*$, whereas the original formulation \crefl{eq: weak wave} is not well-posed.

Nevertheless, considering the discretization $\delta_n \deq (\frac{1}{n},\frac{1}{n})$, both discrete systems \crefl{eq: discrete weak wave,eq: discrete well-posed weak wave} possess a unique solution for all $n\in \N$ -- and the discrete solutions coincide.

Stability and convergence are asymptotic quantities, i.e., we are interested in the limit as $n\to\infty$. Typically, one would plot errors $\norm{u^{\delta_n}_* - u_*}_{\Asb}$ and $\norm{\bar{u}^{\delta_n}_* - \bar{u}_*}_{\As,\delta_n}$ for some exact or reference solutions $u_*$ and $\bar{u}_*$, respectively. However, as the original problem is not well-posed, we cannot expect $u_*$ to exist! This is the reason why we plot $\norm{u^{\delta_n}_*}_{\Asb}$ and $\norm{\bar{u}^{\delta_n}_*}_{\As,\delta_n}$ for $n\to\infty$. In the case of convergence, these quantities should converge to a limit as $n\to\infty$.

\begin{figure}[htb!]
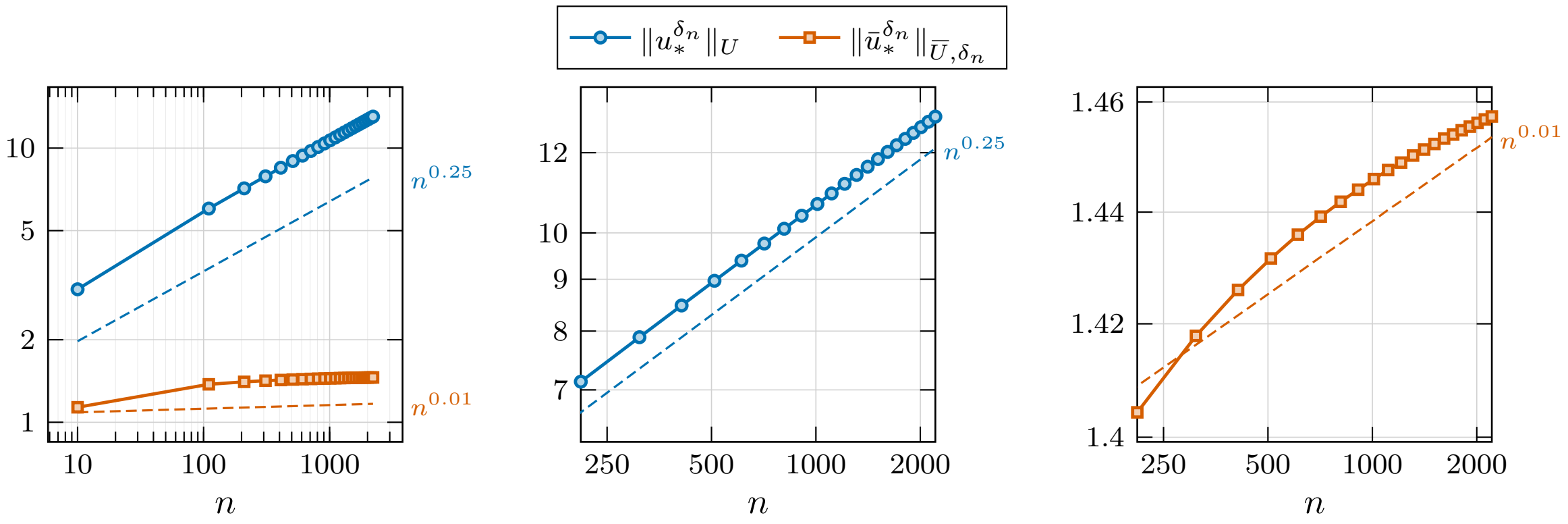

    \centering
    \inputplot{legend_diverging}\\[0.5ex]
    \inputplotrow[ratio=1]{\textwidth}{diverging_norm,diverging_norm_zoom_normU,diverging_norm_zoom_normUbar}
        \caption{Norms $\norm{u^{\delta_n}_*}_{\Asb}$ and $\norm{\bar{u}^{\delta_n}_*}_{\As,\delta_n}$ of the discrete solutions of \crefl{eq: discrete weak wave,eq: discrete well-posed weak wave}, respectively, over $n$ using the discretization $\delta_n \deq (\frac{1}{n},\frac{1}{n})$.
        Center/right: Zoom-in over the interval $210 \leq n \leq 2210$ for both curves separately.}
    \label{fig: wellposedness}
\end{figure}

Our results are shown in \Cref{fig: wellposedness}, the original discretization in blue, the extended one in orange. Since the discrete solutions coincide, the \enquote{only} difference is the norm in which the discrete approximation is measured. We clearly see that the blue line (even the zoom-in in the center picture) grows as $n\to\infty$, which confirms that the standard discretization does not converge. The behavior of the orange line corresponding to the extended problem is much better. However, from the left figure one might deduce that the norm is still growing. But as we can see from the zoom-in on the right, this is not the case. Hence, $\lim_{n\to\infty} \norm{\bar{u}_*^{\delta_n}}_{\As,\delta_n}<\infty$, whereas $\lim_{n\to\infty} \norm{u^{\delta_n}_*}_{\Asb} = \infty$.

\subsection{The Stokes problem}
As a second example, we consider the Stokes problem. This is interesting as the mixed variational formulation is well-known to be well-posed on the continuous level, but there are several asymptotically instable mixed finite element discretizations (see e.g.\ \cite{BraessFE} and references therein). Hence, we want to study the effect of the extended discretization.

For a spatial domain $\Omega\subset \R^d$, boundary functions $\vecarrow{g}:\partial\Omega\ra\R^d$ and  right-hand sides $\vecarrow{f}:\Omega\to\R^d$, consider the  Stokes equation to find the velocity $\vecarrow{u}=(u_1,...,u_d)^T:\Omega\ra\R^d$ and the pressure $p:\Omega\ra\R$ such that
\begin{equation}\label{eq: stokes point wise}
    -\Delta \vecarrow{u} - \nabla p = \vecarrow{f}\text{ in }\Omega,\qquad
    \nabla \cdot \vecarrow{u}=0\text{ in }\Omega,\qquad
    \vecarrow{u}=\vecarrow{g}\text{ on }\partial\Omega,
\end{equation}
with $\Delta\vecarrow{u} = (\Delta u_1, ..., \Delta u_d)^T$.
Again, applying some homogenization if needed, we assume without loss of generality, that $\vecarrow{g}=0$.

\subsubsection{Well-posed mixed variational formulation}
Let $\Asb := X\times M := H^1_0(\Omega;\R^d)\times L^2_0(\Omega)$, where $L^2_0(\Omega)\deq \set[\big]{p\in L^2(\Omega):\,\bintegral{\Omega}{}{ p(x)}{x}=0}$. Then, the differential operators $A:\,  X\to X'$ and $D:X \to M'$, $X'=H^{-1}(\Omega;\R^d)$, are given by
\begin{equation}
    \pairing{A \vecarrow{u}, \vecarrow{v}}{X} \deq \inner{\nabla \vecarrow{u},\nabla \vecarrow{v}}_{L^2(\Omega;\R^{d\times d})},\quad
    \pairing{D \vecarrow{u}, q}{M} \deq \inner{\nabla \cdot \vecarrow{u}, q}_{L^2(\Omega)}\quad
    \forall \vecarrow{u}, \vecarrow{v}\in X,\ \forall q\in M,
\end{equation}
with $\nabla \vecarrow{u}$ denoting the Jacobian of $\vecarrow{u}\in X$.
Then, given $\vecarrow{f} \in X'$, we set
\begin{equation}
    \Bb \deq \begin{pmatrix}
        A & D^* \\ D & 0
    \end{pmatrix},\qquad
    f \deq \begin{pmatrix}
        \vecarrow{f} \\ 0
    \end{pmatrix},
\end{equation}
which defines the mixed variational formulation of the Stokes problem. It is well known that $\Bb\in\Lis(U,U')$, e.g. \cite[Chapter\,I, Thms.\ 4.1 \& 5.1]{GirauR1986} or \cite{BraessFE}, i.e., the mixed formulation is well-posed, we do not need any extension. In fact, we have $\As=\Asb$ and $\B=\Bb$. However, the norms are different, i.e.,
\begin{align*}
    \norm{(\vecarrow{u},p)}_{\Asb}^2
     & = \norm{(\vecarrow{u},p)}_{X\times M}^2
    = \norm{\vecarrow{u}}_{H^1(\Omega;\R^d)}^2
    + \norm{p}_{L^2(\Omega)}^2, \\
    \norm{(\vecarrow{u},p)}_{\As}^2
     & = \norm{B(\vecarrow{u},p)}_{X'\times M'}^2
    = \norm{-\Delta\vecarrow{u}-\nabla p}_{H^{-1}(\Omega;\R^d)}^2
    + \norm{\nabla\cdot\vecarrow{u}}_{L^2 (\Omega)}^2,
\end{align*}
for $(\vecarrow{u},p)\in U= X\times M$, but they are equivalent.

\subsubsection{Infeasible discretizations}
Uniformly stable discretizations for the Stokes problems are well-known for several decades now. This is due to the understanding of the uniform inf-sup- (also known as Ladyzhenskaja-Babu\v{s}ka-Brezzi, LBB-) condition. We are interested here to examine the effect of the approach of discretizing the completion. To this end, we start by two discretizations, which are known to be inappropriate. We use $\Omega = (0,1)^2$, i.e., $d=2$, for that purpose.

\paragraph{An ill-posed discretization.}
We consider the discretization as introduced in \cite[Chapter\,I, \S3.3]{GirauR1986}, i.e., for $n\in\N$, $h\deq \frac{1}{n}$ and $\delta \deq (h,h)$, let $\cT^\delta_\square$ be an $\delta$-equidistant rectangular mesh of $\Omega$ and define
\begin{equation*}
    \Asb^\delta \equiv \Ts^\delta
    \deq X^\delta\times M^\delta,
    \qquad\text{where }
    X^\delta \deq X \cap \PolQ^1_{\mathrm{C}}(\cT^\delta_\square),
    \qquad
    M^\delta \deq M \cap \PolQ^0(\cT^\delta_\square).
\end{equation*}
For $D^* : M^\delta \to [X^\delta]'$, it is known e.g.\ from  \cite{GirauR1986}, that the kernel of $D^*$ is non-trivial. To be precise, $\kernel(D^*) = \spann\set{\lambda^\delta}$, where $\lambda^\delta:\Omega \to \set{-1,1}$ is a so-called \emph{checker-board} function.

As a consequence, $\Bb\not\in\Lis(\Asb^\delta,[\Asb^\delta]')$, which means that the arising non extended discretization \crefl{eq: discrete system (not extended)} of the Stokes problem leads to an ill-posed discrete system.

Since the extended Stokes problem is the same as the original one, also a  discretization of the extended formulation leads to exactly the same ill-posed discrete operator. Hence, without starting by a well-posed discretization, the extension cannot cure ill-posedness.

\paragraph{An instable discretization.}
We recall the well-known modification of the above ill-posed system yielding a well-posed but asymptotically unstable discretization. Denote by $D_\delta^*\in\mathcal{L}(M^\delta, [X^\delta]')$ the operator defined by $\pairing{D_\delta^*q^\delta,\vecarrow{v}^\delta}{X}:= \inner{\nabla\cdot \vecarrow{v}^\delta, q^\delta}_{L_2(\Omega)}$ for all $q^\delta\in M^\delta$ and all $\vecarrow{v}^\delta\in X^\delta$, we set
\begin{equation*}
    \mathcal{\Asb}^\delta \equiv \mathcal{\Ts}^\delta \deq X^\delta\times \mathcal{M}^\delta,\qquad \text{where }
    \mathcal{M}^\delta \deq [\text{ker}(D_\delta^*)]^\bot, \footnotemark
\end{equation*}%
\footnotetext{$[\text{ker}(D_\delta^*)]^\bot
        =\{ p^\delta\in M^\delta:\, \inner{p^\delta,q}_{L_2(\Omega)} = 0
        \,\,\forall q\in M
        \text{ such that }
        \inner{\nabla\cdot \vecarrow{v}^\delta, q}_{L_2(\Omega)} = 0
        \,\,\forall \vecarrow{v}^\delta\in X^\delta\}$.}%
it is known, that $D^* \in \Lis(\mathcal{M}^\delta,[{X}^\delta]')$, but $\norm{D^{-*}}_{\cL([{X}^\delta]',\mathcal{M}^\delta)} \in \Onot(h)$, see e.g.\ \cite[Chapter\,II, Lemma 3.5, 3.6]{GirauR1986}. In particular, $\Bb\in\Lis(\mathcal{\Asb}^\delta,[\mathcal{\Asb}^\delta]')$ but $\norm{\Bb^{-1}}_{\cL([\mathcal{\Asb}^\delta]',\mathcal{\Asb}^\delta)} \in \Onot(h)$, i.e., the discretization \crefl{eq: discrete system (not extended)} using $\mathcal{\Asb}^\delta \equiv \mathcal{\Ts}^\delta$ leads to a well-posed, but instable discrete system.
In \Cref{fig: stokes: instable}, we plot the operator norm $\norm{\Bb^{-1}}_{\cL([\mathcal{\Asb}^\delta]',\mathcal{\Asb}^\delta)}$ over $h=\frac{1}{n}$ using the discretizations $\delta_n \deq (\frac{1}{n},\frac{1}{n})$ and clearly see that it deteriorates as $h\to 0$.
\begin{figure}[htb!]
    \centering
    \inputplot[width=0.65\textwidth, ratio=0.45]{stokes_instability}
    \caption{Stokes problem: Operator norms $\norm{\Bb^{-1}}_{\cL([\mathcal{\Asb}^\delta]',\mathcal{\Asb}^\delta)}$ of the standard and $\norm{\B^{-1}}_{\cL([\mathcal{\As}^\delta]',\mathcal{\As}^\delta)}$ of the ``extended'' discretization for $\delta \deq (\frac{1}{n},\frac{1}{n})$ over $h=\frac{1}{n}$.}
    \label{fig: stokes: instable}
\end{figure}

On the other hand, by \cref{lm: discrete problem+norm stable}, the discretization \crefl{eq: abstract discrete problem} of the extended formulation is optimally stable. This can also be observed numerically, the operator norms are in fact unity, see \Cref{fig: stokes: instable}. As before, the discrete solutions are identical, but since we measure the error in a different (but here still equivalent) norm, we obtain uniform stability. We will stress the impact of this fact in the  context of model order reduction in \S\crefl{sec:mor:optimally stable spaces}.

\section{Model Order Reduction of parameterized PDEs}\label{ch: mor}
As mentioned earlier, we aim at using the introduced framework also within model order reduction of parameterized partial differential equations (PPDEs) using the \emph{Reduced Basis Method} (RBM). We briefly recall the notion and well-known facts from the literature, see e.g.\ \cite{Haasdonk:RB,Rozza:RB,Quarteroni:RB,Urban:CIME}.

\subsection{The Reduced Basis Method (RBM)}
Let $\cP\subset\R^P$, $P\in\N$, be a compact parameter set. Then, consider a \emph{parameterized} PDE 
\begin{equation}\label{eq: abstract PPDE}
    \text{find }u(\mu) \in \Asb:\quad \Bb(\mu)\, u(\mu) = f(\mu)
    \quad \text{in } \Ts',
\end{equation}
where the parameterized operator $\Bb(\mu)$ and right-hand side $f(\mu)$ are assumed to admit an \emph{affine decomposition} of the form  
\begin{equation*}
    B(\mu) = \sum_q^{Q_B} \vartheta_q^B(\mu)\, B_q,\quad
    f(\mu) = \sum_q^{Q_f} \vartheta_q^f(\mu)\, f_q,
    \qquad
    \text{where } \vartheta_q^B,\vartheta_q^f:\cP\ra\R,
\end{equation*}
and $B_q$ and $f_q$ are parameter-independent operators and functions, respectively. We shall assume that \eqref{eq: abstract PPDE} is well-posed for all parameters $\mu\in\cP$, i.e., $\Bb(\mu) \in \Lis(\Asb, \Ts')$.

The next ingredient is a \enquote{detailed discretization} by $\Asb^\cN\subset\Asb$, $\Ts^\cN\subset\Ts$ of dimension $\cN=\dim(\Asb^\cN)=\dim(\Ts^\cN)\gg 1$ in such a way that the detailed solution 
\begin{equation}\label{eq: truth}
    \text{find }u^\cN(\mu) \in \Asb^\cN:\quad \Bb(\mu)\, u^\cN(\mu) = f(\mu)
    \quad \text{in } [\Ts^\cN]',
\end{equation}
is indistinguishable from the exact solution $u(\mu)$, assuming that  $\Bb(\mu) \in \Lis(\Asb^\cN, [\Ts^\cN]')$ for all $\mu\in\cP$. This is the reason why this is also called the \enquote{truth} or \emph{full order model (FOM)}. It can be realized e.g.\ by a finite element method on a sufficiently fine grid. However, the complexity $\cN$ is too large for multi-query, real-time or cold-computing scenarios. 

The idea of the RBM is to replace the high-dimensional FOM spaces $\Asb^\cN$,  $\Ts^\cN$ by some low-dimensional RB spaces $\Asb_n \subset \Asb^\cN$, $\Ts_n \subset \Ts^\cN$ of dimension $n\ll\cN$ and the \emph{reduced-order model} (ROM) amounts to 
\begin{equation}\label{eq: abstract rom}
    \text{find } u_n(\mu)\in \Asb_n \quad :\quad \Bb(\mu)\, u_n(\mu) = f(\mu)\text{ in }\Ts_n',
\end{equation}
assuming that  $\Bb(\mu) \in \Lis(\Asb_n, \Ts_n')$ for all $\mu\in\cP$. The RB trial spaces are constructed in an offline phase by maximizing an a posteriori error estimate $\Delta_n(\mu)$ over a finite training set $\cP_{\text{train}}\subset\cP$, identifying a sample set $S_n=\{ \mu^{(1)},...\mu^{(n)}\}\subset\cP_{\text{train}}$, computing snapshots $\xi_i:=u^N(\mu^{(i)})$ and setting $\Asb_n:=\text{span}\{ \xi_1,...,\xi_n\}$ (this is known as the weak greedy algorithm). The RB test space $\Ts_n$ can be chosen as $\Asb_n$ in the coercive case or by supremizers in the inf-sup-stable case, \cite{RozzaVeroy2007}. The error estimate is a residual based one, i.e., 
    \begin{equation}\label{eq: surrogate}
        \nabla_n(\mu) :=  \frac{\norm{r_n(\mu)}_{[\Ts^{\cN}]'}}{\gamma^\cN_\mu}
        \leq \norm{u_n(\mu) - u^{\cN}(\mu)}_{\Asb} 
        \leq 
        \frac{\norm{r_n(\mu)}_{[\Ts^{\cN}]'}}{\beta_\mu^\cN}
        =: \Delta_n(\mu),
    \end{equation}
where the residual $r_n(\mu)\in [\Ts^{\cN}]'$ is defined by $r_n(\mu):= f(\mu)-B(\mu)\, u_n(\mu)$, $\gamma^\cN_\mu$ denotes the continuity- and $\beta_\mu^\cN$ the inf-sup-constant, both possibly $\mu$-dependent. \Cref{eq: surrogate} shows that the dual norm of the residual, $\norm{r_n(\mu)}_{[\Ts^{\cN}]'}$ is in fact a surrogate for the FOM error. Moreover, it is known that $\Delta_n(\mu)$ can be computed with complexity independent of $\cN$ (termed \enquote{online efficient}). This allows to use large training sets $\cP_{\text{train}}$ in the greedy algorithm and also an a posteriori error control of the reduced approximation.

A benchmark for the best possible RB approximation is the \emph{Kolmogorov $n$-width}
\begin{equation}\label{eq:def-Kolmogorov}
    d_n(\cP) 
    \deq \inf_{\substack{\Asb_n\subset\Asb^\cN\\ \dim(\Asb_n)=n}} \sup_{\mu \in\cP} \,
    \inf_{v_n \in \Asb_n} \,
    \norm{v_n - u^{\cN}(\mu)}_{\Asb}.
\end{equation}
It is known that $d_n(\cP)$ decays exponentially fast as $n\to\infty$ for affine, inf-sup-stable problems, \cite{OR16,Urban:CIME} but may be very poor for transport and wave-type problems, \cite{AGU25,GU19,OR16}. This latter limitation is one of the reasons why we want to study the effect of the completion and extension approach towards the RBM.

\subsection{The RBM, completion and extension}
We are now going to describe the application of our completion-and-extension framework towards the RBM. If the original operator equation \eqref{eq: abstract PPDE} is well-posed, we do not need the completion-and-extension mechanism. However, if $\Bb(\mu) \not\in \Lis(\Asb, \Ts')$, we could replace \eqref{eq: abstract PPDE} by the extended one in the spirit of \eqref{eq:well-posed operator-equation}, namely
\begin{equation}\label{eq: abstract PPDE-completion}
    \text{find }\bar{u}(\mu) \in \As(\mu):\quad \B(\mu)\, \bar{u}(\mu) = f(\mu)
    \quad \text{in } \Ts'.
\end{equation}
Since $\As(\mu)$ is the completion of $\Asb$ w.r.t.\ to a $\mu$-dependent norm $\norm{\B(\mu)\cdot}_{\Ts'}$, $\As(\mu)$ depends on the parameter, both as a set and its topology. 
Next, if a uniformly stable FOM is known, we do not need the completion-and-extension mechanism. Otherwise, the FOM reads
\begin{equation}\label{eq: abstract fom-completion}
    \text{find } \bar{u}^\cN(\mu) \in \As^\cN(\mu) \quad :\quad \B(\mu)\, \bar{u}^\cN(\mu) = f(\mu)\text{ in }[\Ts^\cN]'.
\end{equation}
Again, we see a difference to the FOM in \eqref{eq: truth}, namely, the trial space $\As^\cN(\mu)$ as set depends on the parameter due to the completion\footnote{When using the specific discretization introduced in \S\crefl{sec: discretization} as FOM, $\As^\cN(\mu)$, as a set, is parameter independent.} and also through its topology $\inner{\cdot,\cdot}_{\As^\cN(\mu)}$. Hence, we are leaving the \enquote{standard} route of the RBM. 
In this setting, the full-order \emph{continuity} and \emph{inf-sup constants} are given by
\begin{equation}\label{eq:gamma-beta-cN}
    \gamma^\cN_\mu \deq \norm{\Bb(\mu)}_{\cL(\As^\cN(\mu), [\Ts^\cN]')}
    =
    \beta_\mu^\cN \deq \frac{1}{\norm{\Bb(\mu)^{-*}}_{\cL([\As^\cN(\mu)]', \Ts^\cN)}} = \frac{1}{\norm{\Bb(\mu)^{-1}}_{\cL([\Ts^\cN]', \bar\Asb^\cN(\mu))}}
    = 1,
\end{equation}
respectively, with $\Bb(\mu)^{-*} \deq (\Bb(\mu)^*)^{-1}$. The fact that both constants are optimal arises from the presented completion-and-extension approach, in particular \cref{lm: discrete problem+norm stable}. This further elevates the online efficient error surrogate \crefl{eq: surrogate} to an error identity.

\subsubsection{Optimally stable RB trial and test spaces}\label{sec:mor:optimally stable spaces}
The determination of a reduced space is again done by an offline greedy method maximizing an a posteriori error estimator to be detailed below. The chosen snapshots are $\xi_i:= \bar{u}^\cN(\mu^{(i)})$, $i=1,...,n$ and the RB space is defined as above as \begin{align*}
    \Asb_n:=\text{span}\{ \xi_1,...,\xi_n\}
    \subset \bigcup_{i=1}^n \As^\cN(\mu^{(i))}).
\end{align*} 
Hence, as a set, the reduced trial space $\As_n(\mu) \deq (\Asb_n, \inner{\cdot,\cdot}_{\As_n(\mu)})$ is independent of the parameter, but is equipped with the $\mu$-dependent topology induced by $\inner{\cdot,\cdot}_{\As_n(\mu)} \deq \inner{\B(\mu)\cdot,\B(\mu)\cdot}_{[\Ts_{n}(\mu)]'}$. Note, however, that the parameter $\mu\in\cP$ is given in the \emph{online} phase. A common choice for the reduced test space is given by the so-called \emph{supremizing operator}
\begin{equation}\label{eq: abstract optimal reduced testspace}
    \Ts_n(\mu) \deq S_\mu^{\cN}(\Asb_n),
    \qquad 
    S_\mu^{\cN} \deq R_{\Ts^{\cN}}^{-1} \Bb(\mu): \Asb^\cN \ra \Ts^{\cN},
\end{equation}
\cite{RozzaVeroy2007}.\footnote{Clearly, $S_\mu^{\cN}$ can be extended to $\As^\cN$.} It is notable, that the supremizer can efficiently be applied by an offline-online decomposition, so that the $\mu$-dependent reduced test basis functions can be determined online efficient. Using the supremizers yields optimal stability, in particular, it is easy to see that \crefl{eq: abstract rom} is well-posed. Thus, we can always assume that \crefl{eq: abstract rom} is well-posed, i.e. $\Bb(\mu) \in \Lis(\As_n(\mu), [\Ts_n(\mu)]')$. The analogy to \eqref{eq: surrogate} reads
   \begin{equation}\label{eq: surrogate-extended}
        \norm{u_n(\mu) - u^{\cN}(\mu)}_{\As(\mu)} 
        = \norm{r_n(\mu)}_{[\Ts^{\cN}]'}
        =: \Delta_n(\mu),
    \end{equation}
i.e., error and residual coincide, we obtain an \emph{error-residual-identity} instead of an error surrogate.

\begin{remark}\label{rm: error-residual-identity}
    By using the presented completion-and-extension approach,  \cref{lm: discrete problem+norm stable} yields that $\gamma_\mu^\cN = \beta_\mu^\cN = 1$. This has (at least) three effects:
    \begin{compactitem}
        \item We do not need any offline or online computations for bounds for the continuity and coercivity constants using e.g.\ the \emph{Successive Constraint Method (SCM)}, \cite{SCM}.        
        \item The bounds are in fact equalities, \eqref{eq: surrogate-extended}.
        \item The error identity is computable online-efficient.
    \end{compactitem}
    This is different from existing approaches like the double greedy method \cite{DahmenPleskenWelper2014} or operator-dependent test spaces \cite{BrunkenSmetanaUrban2019} to achieve stability. Related reduced models based upon optimally stable ultraweak or space-time DPG formulations can be found in \cite{EngwerOhlbergerRenelt2024,KeithOhlberger2026}. 
\end{remark}

\subsubsection{The Kolmogorov \texorpdfstring{$n$}{n}-width}
The use of a parameter-dependent topology changes the notion of Kolmogorov $n$-width. In fact, the definition \eqref{eq:def-Kolmogorov} does not apply for parameter-dependent approximation spaces. However, as the trial spaces are independent of $\mu$ as sets (just the topology changes), the only difference is the norm in which the error is measured. Since it is known (see e.g.\ \cite{cohen2016kolmogorov}) that the Kolmogorov $n$-width is invariant under holomorphic transformations (that are independent of the parameter), we do not expect that the completion-and-extension approach yields a significant improvement of the rate. We will investigate this by numerical experiments.

\subsection{The parameterized wave equation}\label{sec: modred wave}

Let us now consider a parametric version of the wave equation \crefl{eq: pointwise wave} using a variable wave speed $\mu>0$, i.e.,
\begin{equation}\label{eq: pointwise parametric wave}
    \partial_{tt} u - \mu \Delta_{x} u = f_\circ\text{ in $Q$,}
    \quad
    u(0) = u_0 \text{ in $\Omega$,}
    \quad
    \partial_t u(0) = u_1 \text{ in $\Omega$,}
    \quad
    u = g\text{ on $I \times \partial\Omega$}.
\end{equation}
We only need to modify the definition of the operator in \eqref{eq: weak wave data:b}, which now reads
\begin{equation*}
    \pairing{\Bb(\mu) u,v}{\Ts} \deq -\inner{\partial_t u, \partial_t v}_{L^2(Q)} + \mu \inner{\nabla_x u,\nabla_x v}_{L^2(Q)}\qquad \forall u\in\Asb,\, \forall v\in\Ts,
\end{equation*}
with $\Asb$, $\Ts$ defined in \eqref{eq: weak wave data:a}.
Thus, the extended trial space $\As(\mu)$ is parameter-dependent as set (completion of $\Asb$ w.r.t.\ $\norm{\Bb(\mu)\cdot}_{\Ts'}$) and equipped with the parameter dependent norm $\norm{\cdot}_{\As(\mu)} \deq \norm{\B(\mu)\cdot}_{\Ts'}$.

\paragraph{Discretization.}
Next, using the same discrete spaces $\Asb^\delta,\Ts^\delta$ as in \crefl{eq: both discrete weak wave}, we obtain the discrete parametric problems
\begin{subequations}\label{eq: both discrete parametric weak wave}
    \begin{alignat}{2}
         & \text{find } u^\delta(\mu) \in \Asb^\delta\            &  & :\
        \Bb(\mu) u^\delta(\mu) = f\text{ in } [\Ts^\delta]',\label{eq: discrete parametric weak wave}
        \\
         & \text{find } \bar{u}^\delta(\mu) \in \As^\delta(\mu)\  &  & :\  \B(\mu) \bar{u}^\delta(\mu) = f\text{ in } [\Ts^\delta]',\label{eq: discrete parametric well-posed wave}
    \end{alignat}
\end{subequations}
replacing \crefl{eq: discrete weak wave,eq: discrete well-posed weak wave}, respectively, with $\As^\delta(\mu) \equiv (\Asb^\delta, \inner{\cdot,\cdot}_{\As(\mu),\delta})$, i.e., $\As^\delta(\mu)$ is parameter independent as set, but equipped with the parameter dependent inner product $\inner{\cdot,\cdot}_{\As(\mu),\delta} \deq \inner{\B(\mu)\cdot,\B(\mu)\cdot}_{[\Ts^{\delta}]'}$.

\textbf{CFL:} For the discrete systems \crefl{eq: both discrete parametric weak wave} to be well-posed, the mesh size $\delta \deq (\Delta t,h)$ has to satisfy the CFL condition $\frac{h}{\Delta t} \geq \sqrt{\mu}$. Hence, using $\delta \deq (\frac{1}{n},\frac{1}{n})$, $n\in\N$, limits the wave speed to $\mu\leq 1$.

\textbf{Hilbert transform:}
This can be avoided by using a  discretization based on a \emph{modified Hilbert transformation} in time, \cite{LoescSZ2022,LoescSZ2024}: Let $\cT^{\Delta t}_\square$ be an $\Delta t$-equidistant rectangular mesh of $I$, $\cT^{h}_\square$ be an $h$-equidistant rectangular mesh of $\Omega$ and let \enquote{$\otimes$} denote the tensor product of vector spaces. Then, set
\begin{equation}\label{eq: spaces hilbert discretization}
    \Asb^\delta \deq \Asb \cap \parens[\big]{\PolQ^1_{\mathrm{C}}(\cT^{\Delta t}_\square) \otimes \PolQ^1_{\mathrm{C}}(\cT^{h}_\square)},\qquad
    \Ts^\delta \deq \Ts \cap \parens[\big]{\cH\PolQ^1_{\mathrm{C}}(\cT^{\Delta t}_\square) \otimes \PolQ^1_{\mathrm{C}}(\cT^{h}_\square)},
\end{equation}
where $\cH \in \Lis(H^1_{0,}(I), H^1_{,0}(I))$ denotes the isometric modified Hilbert transformation, \cite{LoescSZ2022,LoescSZ2024}. The arising discrete problems are then well-posed, independent of $\delta =(\Delta t,h)$.

\paragraph*{Data.}
We consider \crefl{eq: pointwise parametric wave} for $f_\circ \equiv u_1 \equiv g \equiv 0$ and choose different initial values $u_0:\Omega \ra [0,1]$, $x \in \Omega$, in order to enforce solutions of different regularity.

\begin{table}[!htb]
    \begin{center}
        \renewcommand*{\arraystretch}{1.2}
        \begin{tabular}{r|l|l}
            $\#$ & $u_0$                                            & $u_0 \in H^s(\Omega)$ \\ \hline\hline
            1    & $\chi_{[\frac{1}{4},\frac{3}{4}]}(x)$
                 & $s< 0.5$ \\ \hline
            2    & $1 - \abs{2x-1}$                                 & $s< 1.5$ \\ \hline
            3    & $1 - \abs{2x-1}^2 + \abs{2x-1}^2 \log\abs{2x-1}$
                 & $s< 2.5$ \\ \hline
            4    & $\sin(\pi x)$                                    & analytic
        \end{tabular}
        \caption{\label{Tab:WaveData}Data for the numerical experiments for the parametric wave equation.\protect\footnotemark}
    \end{center}
\end{table}
\footnotetext{i) $\chi_A$ denotes the characteristic function: $\chi_A(x) \deq 1$ if $x\in A$ and $\chi_A(x) \deq 0$ otherwise; ii) we use the convention $0\log(0)=0$; iii) the regularity statements hold by $\chi_A(x),\log\abs{x} \in H^s_{\text{loc}}(\R)$ if and only if $s<0.5$ (assuming $A\subset\R$).}

\begin{figure}[!htb]
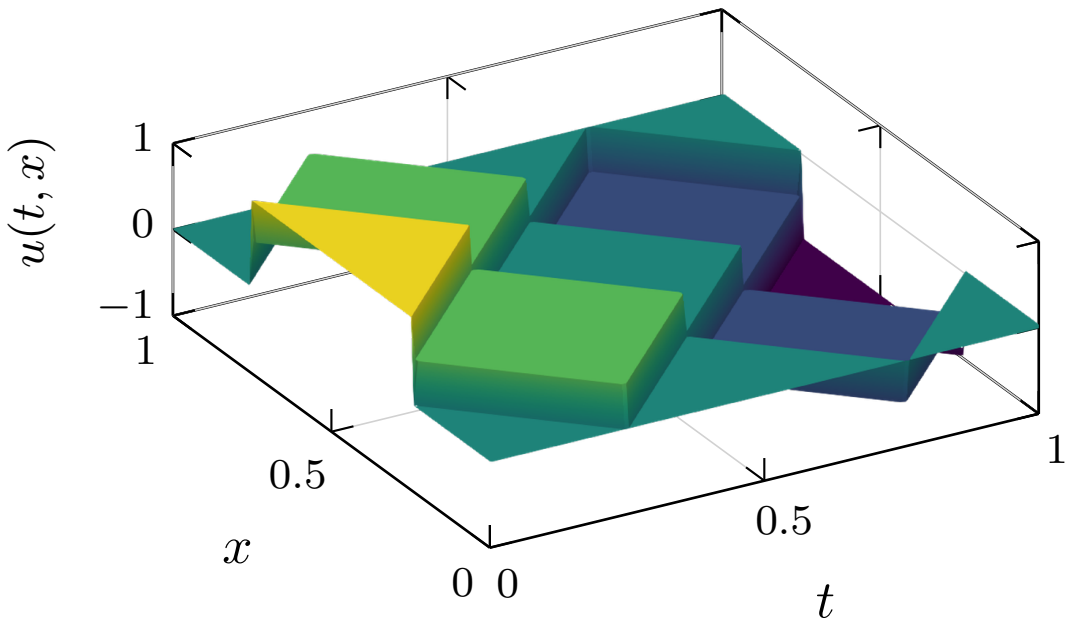
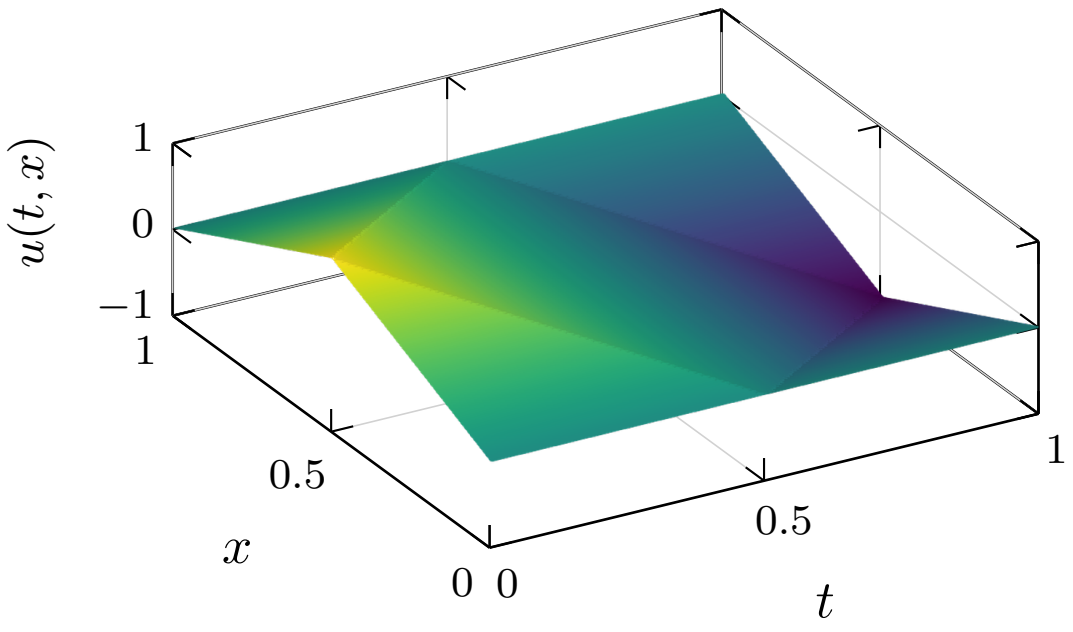
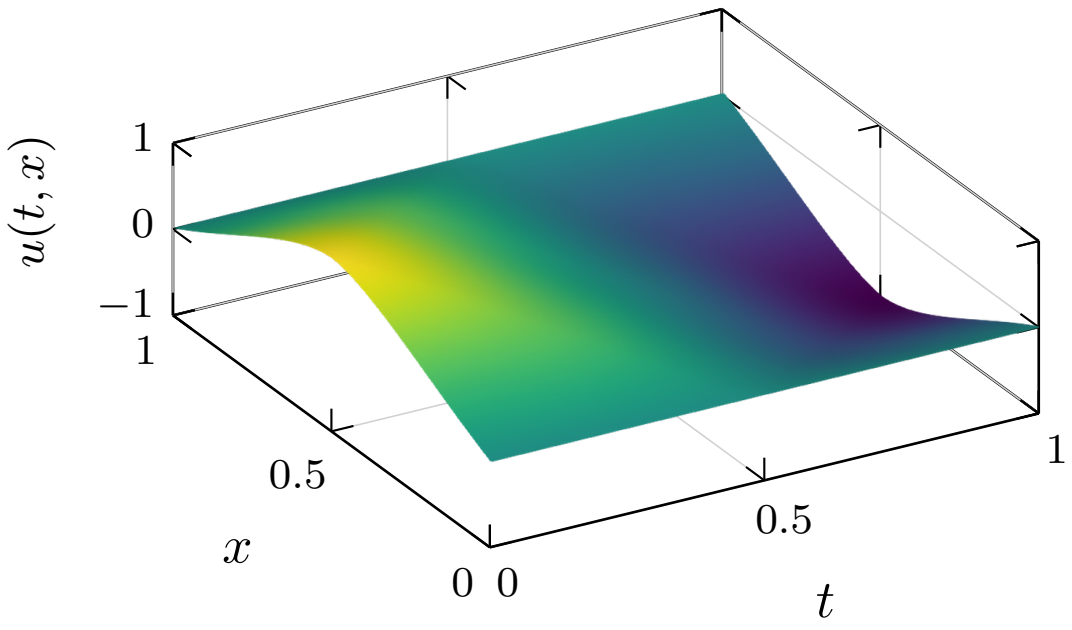
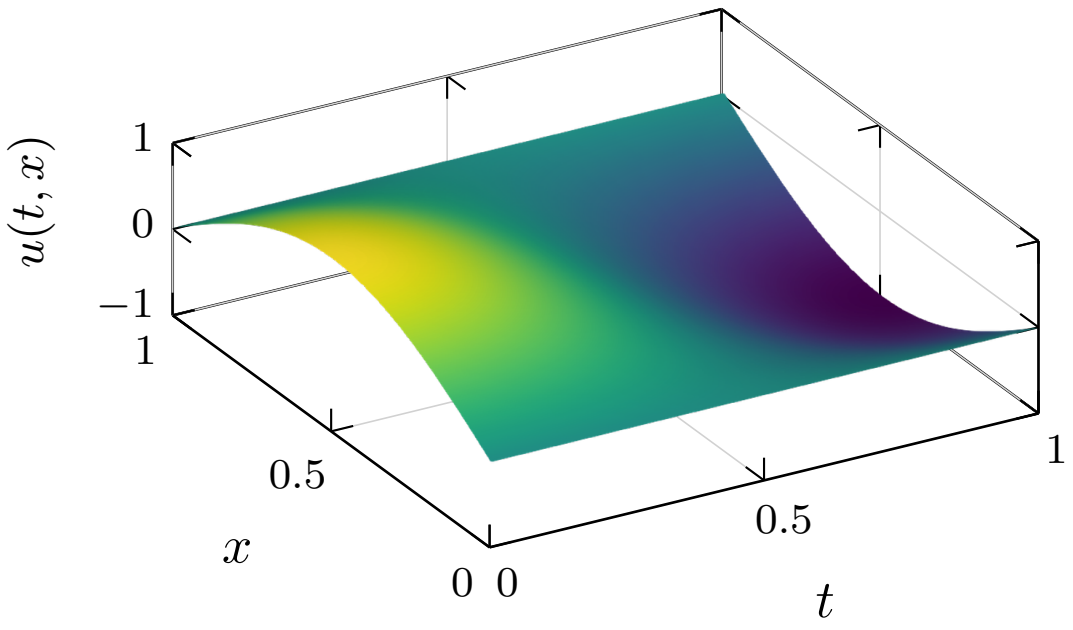

    \centering
    \begin{subfigure}[t]{0.48\textwidth}
        \centering
        \inputplot[width=\linewidth]{solution_L2}
        \caption{$\#1$: $u_0 \in H^s(\Omega)$, $s< 0.5$.}
    \end{subfigure}%
    ~
    \begin{subfigure}[t]{0.48\textwidth}
        \centering
        \inputplot[width=\linewidth]{solution_H1}
        \caption{$\#2$: $u_0 \in H^s(\Omega)$, $s< 1.5$.}
    \end{subfigure}\\
    \begin{subfigure}[t]{0.48\textwidth}
        \centering
        \inputplot[width=\linewidth]{solution_H2}
        \caption{$\#3$: $u_0 \in H^s(\Omega)$, $s< 2.5$.}
    \end{subfigure}%
    ~
    \begin{subfigure}[t]{0.48\textwidth}
        \centering
        \inputplot[width=\linewidth]{solution_smooth}
        \caption{$\#4$: $u_0$ analytic.}
    \end{subfigure}
    \caption{Parametric wave equation, $\mu=1$:
        Discrete solution for $\delta \deq (\frac{1}{256},\frac{1}{256})$.}
    \label{fig: solutions}
\end{figure}

We use $\delta \deq (\frac{1}{256},\frac{1}{256})$, i.e., the dimension of the full-order models are $\cN = 65.280$. We plot the discrete solutions in \Cref{fig: solutions}.

As we use the same resolution in space and time, the wave speed is limited to $0 < \mu \leq 1$ in case of the CFL discretization. Thus we choose the parameter space to be $\cP \deq [10^{-4},1]$. For the Hilbert transform-based discretization, the wave speed could be chosen arbitrary. However, in order to be able to compare the results, we use the same parameter set $\cP$ in both cases. The training set $\cP_{\text{train}}$ is chosen as an equidistant discretization of $\cP$ of size $\abs{\cP_{\text{train}}}=1.000$. With these choices, we use the greedy method and compute the snapshots with the CFL- and the Hilbert transform discretization. In \Cref{fig: modred}, we monitor the  decay of the worst case approximation errors
\begin{equation}\label{eq: wave worst case error}
    \sup_{\mu\in\cP_{\text{train}}} \norm{u^\delta(\mu) - u_n(\mu)}_{\Asb}
    \qquad\text{and}\qquad
    \sup_{\mu\in\cP_{\text{train}}} \norm{u^\delta(\mu) - u_n(\mu)}_{\As(\mu),\delta}
\end{equation}
in context of \crefl{eq: discrete parametric weak wave,eq: discrete parametric well-posed wave}, respectively.
\begin{figure}[!htb]
    \centering
    \inputplot{legend_modred}\\[0.5ex]
    \begin{subfigure}[t]{0.48\textwidth}
        \centering
        \inputplot[width=\linewidth, ratio=0.7]{modred_standard_H10}
        \caption{CFL-discretized FOM without extension and completion \crefl{eq: discrete parametric weak wave}.}
        \label{fig: modred standard H10}
    \end{subfigure}%
    ~
    \begin{subfigure}[t]{0.48\textwidth}
        \centering
        \inputplot[width=\linewidth, ratio=0.7]{modred_standard_BiV}
        \caption{CFL-discretized extended FOM \crefl{eq: discrete parametric well-posed wave}.}
        \label{fig: modred standard BiV}
    \end{subfigure}\\
    \begin{subfigure}[t]{0.48\textwidth}
        \centering
        \inputplot[width=\linewidth, ratio=0.7]{modred_hilbert_H10}
        \caption{Hilbert transform-discretized FOM without extension and completion \crefl{eq: discrete parametric weak wave}.}
        \label{fig: modred hilbert H10}
    \end{subfigure}%
    ~
    \begin{subfigure}[t]{0.48\textwidth}
        \centering
        \inputplot[width=\linewidth, ratio=0.7]{modred_hilbert_BiV}
        \caption{Hilbert transform-discretized extended FOM \crefl{eq: discrete parametric well-posed wave}.}
        \label{fig: modred hilbert BiV}
    \end{subfigure}
    \caption{Parametric wave equation, RBM: Worst case error \crefl{eq: wave worst case error} over the reduced-order dimension $n$ with the CFL-discretization (top row) and using the Hilbert transform (bottom row), extended well-posed problem \crefl{eq: discrete parametric well-posed wave} (right column) and without extension \crefl{eq: discrete parametric weak wave} (left column).
        \label{fig: modred}}
\end{figure}

There are a number of observations from \Cref{fig: modred}:
\begin{compactitem}
    \item the error decay scales with the smoothness of the initial value $u_0$, even reaching exponential decay for $\#4$, where the solution is analytic. This is analogous to the analytical results for the transport equation in \cite{AGU25}, where it was shown how the decay depends on the regularity of the data. We observe the same here for the wave equation;
    \item the error decays significantly faster for discretizations of the well-posed extension \crefl{eq: discrete parametric well-posed wave} (right column) compared to those based on the standard approach \crefl{eq: discrete parametric weak wave} (left column);
    \item the comparison of the CFL- and the Hilbert transform-based discretization shows no significant difference for the well-posed extended FOM (right column), whereas the Hilbert transform-based discretization seems to outperform the CFL-one for the FOM without extension (left column);
    \item the rates for the extended FOM are very close to $1.0$, $1.5$ and $2.5$ for $\#1$, $\#2$ and $\#3$, respectively;
    \item we stress that the error estimator can be evaluated online-efficient as opposed to e.g.\ \cite{BrunkenSmetanaUrban2019,BFRU22}.
\end{compactitem}

\subsection{The RBM fruit fly: Thermal block}
We finish by showing how the discrete completion-and-extension mechanism applies to a standard problem. The RBM has often been applied to the thermal block on some domain $\Omega\subset\R^d$, which is subdivided as $\Omega=\bigcup_{p=1}^P\Omega_p$ into mutually disjoint subdomains. For $\cP= [\mu_-, \mu_+]^P \subset\R_+^P$, $\Asb=\Ts=H^1_0(\Omega)$, we get the parameterized bilinear form
\begin{align*}
    b(u,v;\mu) := \sum_{p=1}^P \mu_p\, \int_{\Omega_p} \nabla u\cdot \nabla v\, dx.
\end{align*}
We obtain $\As=\Asb$ (as a set) and if we use $\| u\|_{\Asb}:=\| \nabla u\|_{L_2(\Omega)}$, we obtain
\begin{align*}
    \| u\|_{\As(\mu)}^2
     & = \| B_\mu u\|_{H^{-1}(\Omega)}^2
    = \sum_{p=1}^P \mu_p\, \|\Delta u\|_{H^{-1}(\Omega_p)}^2
    = \sum_{p=1}^P \mu_p\, \| u\|_{H^{1}(\Omega_p)}^2,
\end{align*}
which is equivalent to $\|\cdot\|_{\Asb}$, but with parameter-dependent constants, i.e., $\min\{ \mu_1,...,\mu_P\} \| u\|_{\Asb}^2 \le \| u\|_{\As(\mu)}^2 \le \max\{ \mu_1,...,\mu_P\} \| u\|_{\Asb}^2$. For the standard norm, we get $\alpha(\mu)=\mu_-$, $\gamma(\mu)=\mu_+$ for the coercivity and continuity constant, respectively, wehereas these constants are unity w.r.t.\ $\|\cdot\|_{\As(\mu)}$


\printbibliography

\end{document}